\documentclass[11pt,a4paper]{amsart}

\usepackage{amssymb}
\usepackage{graphicx}
\usepackage{nicefrac}
\usepackage{enumitem}
\usepackage{tikz-cd}
\usepackage[pdfusetitle,linktocpage,hidelinks]{hyperref}
\allowdisplaybreaks

\theoremstyle{plain}
\newtheorem{theorem}{Theorem}[section]
\newtheorem{proposition}[theorem]{Proposition}
\newtheorem{lemma}[theorem]{Lemma}
\newtheorem{corollary}[theorem]{Corollary}

\theoremstyle{definition}
\newtheorem{definition}[theorem]{Definition}
\newtheorem{example}[theorem]{Example}

\theoremstyle{remark}
\newtheorem{remark}[theorem]{Remark}

\begin{document}

\title{Morita equivalence for $SQ_{p}$ algebras}
\author{Yeong Chyuan Chung}
\address{School of Mathematics, Jilin University, Changchun 130012, Jilin, P. R. China}
\email{chungyc@jlu.edu.cn}

\author{Zegui Zhang}
\address{School of Mathematics, Jilin University, Changchun 130012, Jilin, P. R. China}
\email{zhangzg26@mails.jlu.edu.cn}

\date{}

\subjclass[2020]{Primary 46L07, 47L10; Secondary 46H20, 46H25, 46B28, 46M05.}
\keywords{Morita equivalence, $SQ_p$ algebras,
$L^p$-operator algebras, $p$-operator spaces,
$p$-Haagerup tensor product, approximation
properties}

\begin{abstract}
    For $1<p<\infty$, we develop a theory of strong Morita equivalence for $SQ_p$ algebras with contractive approximate identities, using the $p$-Haagerup tensor product of $p$-operator bimodules.
    We show that this equivalence is strictly finer than Morita equivalence of Banach algebras in the sense of Lafforgue.
    It preserves the centers of unital algebras up to $p$-completely isometric isomorphism, as well as $p$-nuclearity, the $p$-CCAP, the $p$-CBAP, the $p$-OAP and the strong $p$-OAP.
    The optimal $p$-CBAP constant is also preserved.
    For $L^p$-operator algebras, we establish the invariance of Lee's conditions $C_p$, $C'_p$ and $C''_p$.
    We also study primitive ideal spaces and the Jacobson radical under Banach algebra Morita equivalence and give counterexamples to the preservation of several homological and approximation properties.
    As applications, we establish strong Morita equivalences between the respective full and reduced $L^p$-operator algebras of equivalent locally compact, locally Hausdorff, \'etale groupoids with Hausdorff unit spaces, and between the $\ell^p$ uniform algebra and the $\ell^p$ uniform Roe algebra of a bounded geometry metric space.
\end{abstract}

\maketitle

\tableofcontents

\section{Introduction}
Strong Morita equivalence of $C^*$-algebras, introduced by Rieffel~\cite{Rieffel_Morita_equivalence_for_C-algebras_and_W-algebras}, preserves a wide range of algebraic, analytic and $K$-theoretic properties.
We investigate the extent to which these properties are preserved by Morita equivalences of Banach algebras and of
$SQ_p$ algebras.

Two extensions of Rieffel's theory provide the starting point. Gr{\o}nb{\ae}k~\cite{gronbaek_morita_1995} developed Morita equivalence for Banach algebras with bounded approximate identities using balanced projective tensor products. The existence of a Morita context whose pairings induce surjective maps on these tensor products characterizes his equivalence~\cite[Theorem~4.2]{gronbaek_morita_1995}. A weaker notion, due to Lafforgue and
developed by Paravicini~\cite{Paravicini_Morita_equivalences_and_KK-theory_for_Banach_algebras}, requires only that the linear spans of the pairing ranges be dense in the respective algebras.

In the setting of non-selfadjoint operator algebras, Blecher, Muhly and Paulsen developed a theory based on operator modules and the Haagerup tensor product~\cite{blecher_muhly_paulsen_2000,david_p_blecher_tensor_1991}. Their equivalence recovers Rieffel's strong Morita equivalence for $C^*$-algebras. We extend this approach to the setting of $p$-operator spaces, replacing the Haagerup tensor product and complete contractivity by their $p$-operator space analogues.

A \emph{$p$-Morita context} between $SQ_p$ algebras $A$ and $B$ consists of non-degenerate $p$-operator bimodules ${}_AX_B$ and ${}_BY_A$, together with $p$-completely contractive balanced pairings satisfying the compatibility identities of Definition~\ref{def morita context}, such that the induced maps
\[
    X\overset{h_p}{\otimes}Y\longrightarrow A,
    \qquad
    Y\overset{h_p}{\otimes}X\longrightarrow B
\]
are complete quotient maps. Two $SQ_p$ algebras with contractive approximate identities are called \emph{$p$-strongly Morita equivalent} if such a context exists.

We show that this is an equivalence relation and that the pairings induce $p$-completely isometric isomorphisms
\[
    X\overset{h_p}{\otimes}_B Y\cong A,
    \qquad
    Y\overset{h_p}{\otimes}_A X\cong B
\]
(Proposition~\ref{morita context iso} and Corollary~\ref{cor equivalence relation}). Forgetting the $p$-operator space structures gives Morita equivalence of Banach algebras, but the converse does not hold (Remark~\ref{rem SQP implies banach} and Example~\ref{rem not morita equivalent}). Our main preservation results are as follows.

\begin{theorem}[Theorems~\ref{thm center p} and~\ref{morita invariant approximation}, Corollaries~\ref{cor cp'},
    \ref{cor Cp double prime inv} and~\ref{cor Cp inv}]
    Let $A$ and $B$ be $p$-strongly Morita equivalent $SQ_p$ algebras with contractive approximate identities.
    \begin{enumerate}
        \item[(1)] If $A$ and $B$ are unital, their centers are $p$-completely isometrically isomorphic.

        \item[(2)] The properties of $p$-nuclearity, $p$-CCAP, $p$-CBAP, $p$-OAP and strong $p$-OAP are preserved under this equivalence. Moreover, the optimal $p$-CBAP constants of $A$ and $B$ coincide.

        \item[(3)] If $A$ and $B$ are $L^p$-operator algebras, then each of the conditions $C_p$, $C'_p$ and $C''_p$ is preserved under this equivalence.
    \end{enumerate}
\end{theorem}

Section~\ref{sec banach morita} studies Morita equivalence of Banach algebras in the sense of Lafforgue. Primitive ideal spaces are homeomorphic and Jacobson radicals correspond under coefficient induction. When both algebras have bounded approximate identities, their lattices of closed ideals are order isomorphic and Jacobson semisimplicity is preserved. We also give counterexamples to the preservation of several homological and approximation properties.

Section~\ref{sec examples} treats two classes of examples of $p$-strong Morita equivalence. In both cases, the main task is to construct contractive approximate identities whose elements admit factorizations through contractive rows and columns.

\begin{theorem}[Theorem~\ref{thm groupoid morita}]
    Let $1<p<\infty$, and let $G$ and $H$ be equivalent locally compact, locally Hausdorff, \'etale groupoids with Hausdorff unit spaces.
    Then $F^p\left(G\right)$ and $F^p\left(H\right)$ are $p$-strongly Morita equivalent, and so are $F^p_{red}\left(G\right)$ and $F^p_{red}\left(H\right)$.
\end{theorem}

\begin{theorem}[Theorem~\ref{thm coarse morita}]
    Let $X$ be a metric space of bounded geometry and $1<p<\infty$. Then the $\ell^{p}$ uniform algebra $UB^{p}\left(X\right)$ and the $\ell^{p}$ uniform Roe algebra $B^{p}_{u}\left(X\right)$ are $p$-strongly Morita equivalent.
\end{theorem}

\section{Preliminaries}\label{sec preliminary}
Unless otherwise stated, we fix $1<p<\infty$ and write $q=p/\left(p-1\right)$ for its conjugate exponent. We write $\mathbb{N}=\{1,2,\cdots\}$, and all vector spaces and algebras are over $\mathbb{C}$. For Banach spaces $E$ and $F$, $B\left(E,F\right)$ denotes the Banach space of bounded linear operators from $E$ into $F$, and we write $B\left(E\right)=B\left(E,E\right)$; $K\left(E\right)$ denotes the closed subspace of $B\left(E\right)$ consisting of compact operators.

For $n\in\mathbb{N}$, let $\ell^{p}_{n}$ be $\mathbb{C}^{n}$ equipped with the $\ell^{p}$-norm, and set $M_{n}=M_{n}\left(\mathbb{C}\right)=B\left(\ell^{p}_{n}\right)$. For an $SQ_{p}$ space $E$ (Definition~\ref{def Lp SQp}), $\ell^{p}_{n}\left(E\right)$ denotes the $\ell^{p}$-direct sum of $n$ copies of $E$. More generally, if $E_{1},\cdots,E_{n}$ are Banach spaces, then $E_{1}\oplus_{p}\cdots\oplus_{p}E_{n}$ denotes their $\ell^{p}$-direct sum. For a measure space $\left(X,\mathcal{B},\mu\right)$ we write $L^{p}\left(\mu\right)$ for $L^{p}\left(X,\mathcal{B},\mu\right)$.

An approximate identity for a Banach algebra $A$ is a net $\left(e_{\alpha}\right)$ in $A$ such that $e_{\alpha}a\to a$ and $ae_{\alpha}\to a$ for every $a\in A$. It is bounded if $\sup_{\alpha}\left\|e_{\alpha}\right\|<\infty$, and contractive if $\left\|e_{\alpha}\right\|\leq 1$ for all $\alpha$; $A$ is approximately unital if it has a contractive approximate identity.

A Banach algebra $A$ is non-degenerate if $\overline{\operatorname{span}}\left(A^{2}\right)=A$. A left Banach $A$-module $X$ is non-degenerate if $\overline{\operatorname{span}}\left(AX\right)=X$, and similarly for right Banach modules. A Banach bimodule is non-degenerate if both module actions are non-degenerate.

Unless otherwise stated, all Banach modules considered below are assumed to be non-degenerate. An ideal of a Banach algebra is a closed two-sided ideal, and $\mathcal{I}\left(A\right)$ denotes the set of all ideals of $A$.

\subsection{\texorpdfstring
{$p$-operator spaces and $SQ_p$ algebras}
{p-operator spaces and SQp algebras}}
We begin with the classes of Banach spaces on which the theory is built.
\begin{definition}\label{def Lp SQp}
    For $p \in [1,+\infty)$, a Banach space $E$ is called an \emph{$L^{p}$ space} if it is isometrically isomorphic to some $L^{p}\left(\mu\right)$. A Banach space $E$ is called an \emph{$SQ_{p}$ space} (denoted $E \in SQ_{p}$) if it is isometrically isomorphic to a quotient of a subspace of an $L^{p}$ space.
\end{definition}
The class $SQ_{2}$ is precisely the class of Hilbert spaces while the class $SQ_{1}$ contains all Banach spaces since every Banach space is a quotient of some $L^{1}$ space.

Before turning to operators on these spaces, we record the $L^{p}$-tensor product that linearizes them. Let $\left(\Omega,\Sigma,\mu\right)$ be a measure space and let $X$ be a Banach space, and let $L^{p}\left(\mu,X\right)$ denote the space of Bochner $p$-integrable functions on $\Omega$ with values in $X$. The embedding
$$L^{p}\left(\mu\right)\otimes X\longrightarrow L^{p}\left(\mu,X\right),\qquad f\otimes x\longmapsto f\left(\, \cdot \,\right)x,$$
endows the algebraic tensor product with a norm; its completion is denoted by $L^{p}\left(\mu\right)\otimes_{p}X$ and is isometrically isomorphic to $L^{p}\left(\mu,X\right)$. If $X=L^{p}\left(\mu_{0}\right)$, then $L^{p}\left(\mu\right)\otimes_{p}L^{p}\left(\mu_{0}\right)\cong L^{p}\left(\mu\times\mu_{0}\right)$ isometrically, where $\mu\times\mu_{0}$ is the product measure on $\Sigma\times\Sigma_{0}$, so that $\ell^{p}\left(I\right)\otimes_{p}\ell^{p}\left(J\right)\cong \ell^{p}\left(I\times J\right)$ for index sets $I$ and $J$. When $L^{p}\left(\mu\right)=\ell^{p}_{n}$, we have the canonical isometric identification
\[
    \ell^{p}_{n}\otimes_{p}X\cong\ell^{p}_{n}\left(X\right).
\]

With these spaces at hand, we can introduce the central objects of the theory.
\begin{definition}\label{A}
    A Banach space $X$ is called a \emph{concrete $p$-operator space} if $X$ is a closed subspace of $B\left(E\right)$ for some $E \in SQ_{p}$.
\end{definition}

If $X\subseteq B\left(E\right)$ is a concrete $p$-operator space, the norm on $M_{n}\left(X\right)$ is obtained by regarding it as a subspace of $B\left(\ell^{p}_{n}\left(E\right)\right)$. If $E$ can be chosen to be an $L^{p}$ space, we say that $X$ is a $p$-operator space on an $L^{p}$ space.

The construction of Definition~\ref{A} is, however, representation-dependent. It is therefore convenient to axiomatize it, which leads to the following abstract notion.
\begin{definition}\label{B}
    An \emph{abstract $p$-operator space} is a Banach space $X$ together with a family of norms $\left\|\cdot\right\|_{n}$ on $M_{n}\left(X\right)$, with $\left\|\cdot\right\|_{1}$ equal to the given norm on $X$, satisfying the following axioms:
    \begin{enumerate}
        \item[$\mathcal{D}_{\infty}$:]
        For $u\in M_{n}\left(X\right)$ and $v\in M_{m}\left(X\right)$,
        \[
            \left\|
            \begin{pmatrix}
                u & 0\\
                0 & v
            \end{pmatrix}
            \right\|_{n+m}
            =\max\{\left\|u\right\|_{n},\left\|v\right\|_{m}\}.
        \]

        \item[$\mathcal{M}_{p}$:]
        For $u\in M_{m}\left(X\right)$,
        $\alpha\in M_{n,m}\left(\mathbb{C}\right)$ and
        $\beta\in M_{m,n}\left(\mathbb{C}\right)$,
        \[
            \left\|\alpha u\beta\right\|_{n}
            \leq
            \left\|\alpha\right\|_{B\left(\ell^{p}_{m},\ell^{p}_{n}\right)}
            \left\|u\right\|_{m}
            \left\|\beta\right\|_{B\left(\ell^{p}_{n},\ell^{p}_{m}\right)}.
        \]
    \end{enumerate}
\end{definition}

For a $p$-operator space $X$, we equip the space $M_{m,n}\left(X\right)$ of rectangular matrices with the norm inherited from $M_{m+n}\left(X\right)$ via the embedding
\[
    u\longmapsto
    \begin{pmatrix}
        0 & u\\
        0 & 0
    \end{pmatrix}.
\]
By the axioms $\mathcal{D}_{\infty}$ and $\mathcal{M}_{p}$, the norm is unchanged when a rectangular matrix is embedded into a larger matrix by adjoining zero rows and columns. We write $\left\|\cdot\right\|$ for rectangular matrix norms when the dimensions are clear from the context.

By Le Merdy's representation theorem~\cite[Theorem~4.1]{Factorization_of_p-completely_bounded_multilinear_maps}, every abstract $p$-operator space admits a $p$-completely isometric embedding into $B\left(E\right)$ for some $E\in SQ_p$. We shall therefore simply speak of $p$-operator spaces.

For $SQ_p$ spaces $E$ and $F$, the corner embedding of $B\left(E,F\right)$ into $B\left(E\oplus_p F\right)$ gives it a $p$-operator space structure with
\[
    M_n\left(B\left(E,F\right)\right)
    =B\left(\ell_n^p\left(E\right),\ell_n^p\left(F\right)\right)
\]
isometrically. In particular, the identifications
\[
    E^c=B\left(\mathbb C,E\right),
    \qquad
    \left(E'\right)^r=B\left(E,\mathbb C\right)
\]
define the column and row $p$-operator space structures on $E$ and its Banach dual, respectively.

For a $p$-operator space $X$, we equip $M_n\left(X\right)$ with the matrix norms given by $M_r\left(M_n\left(X\right)\right)=M_{rn}\left(X\right)$, and write $C_n\left(X\right)=M_{n,1}\left(X\right)$ and $R_n\left(X\right)=M_{1,n}\left(X\right)$ for the associated column and row spaces.
Closed subspaces inherit their matrix norms, while quotients by closed subspaces $Y$ are equipped with the norms given by
\[
    M_n\left(X/Y\right)=M_n\left(X\right)/M_n\left(Y\right).
\]
The quotient matrix norms satisfy $\mathcal D_\infty$ by block-diagonal lifting and compression, and $\mathcal M_p$ by applying scalar matrix multiplication to lifts.
A linear map $u:X\longrightarrow Y$ between $p$-operator spaces $X$ and $Y$ induces a map $u_{n}:M_{n}\left(X\right)\longrightarrow M_{n}\left(Y\right)$ defined by $u_{n}\left(\left(x_{ij}\right)\right)=\left(u\left(x_{ij}\right)\right)$. We can therefore single out the maps that are compatible with the matrix norms.
\begin{definition}\label{p-cb}
    Let $X$ and $Y$ be two $p$-operator spaces and let $u:X\longrightarrow Y$ be a linear map. We say that $u$ is \emph{$p$-completely bounded} if the pcb-norm of $u$, given by
    $$\left \| u\right \|_{pcb}=\sup_{n\in\mathbb{N}}\left \| u_{n}\right \|,$$
    is finite. We write $CB_{p}\left(X,Y\right)$ for the space of all $p$-completely bounded maps from $X$ into $Y$ and $CB_{p}\left(X\right)$ for $CB_{p}\left(X,X\right)$. We say that $u$ is \emph{$p$-completely contractive} if $\left \| u\right \|_{pcb}\leq 1$, and \emph{$p$-completely isometric} if each $u_{n}$ is isometric.
\end{definition}
In particular, the $p$-completely bounded maps themselves form a $p$-operator space.

\begin{remark}\label{rem CBp banach}
    Let $X$ and $Y$ be two $p$-operator spaces. Then $CB_{p}\left(X,Y\right)$ with the norm $\left \|\cdot\right \|_{pcb}$ is a Banach space, and $CB_{p}\left(X,Y\right)$ carries a natural $p$-operator space structure with matrix norms on $M_{n}\left(CB_{p}\left(X,Y\right)\right)$ given by the identification $M_{n}\left(CB_{p}\left(X,Y\right)\right)=CB_{p}\left(X,M_{n}\left(Y\right)\right)$. In particular, the $p$-operator dual space of $X$ is $X'=CB_{p}\left(X,\mathbb{C}\right)$.
\end{remark}

By~\cite[Lemma~4.2]{Daws2010}, the dual space $X'=CB_p\left(X,\mathbb C\right)$ agrees isometrically with the Banach dual of $X$. Its matrix norms are given by the identifications
\[
    M_n\left(X'\right)=CB_p\left(X,M_n\right).
\]
Every dual $p$-operator space admits a $p$-completely isometric embedding into $B\left(\ell^p\left(I\right)\right)$ for some index set $I$~\cite[Theorem~4.3]{Daws2010}. In particular, $X'$ and $X''$ are $p$-operator spaces on $L^p$ spaces.

The canonical embedding $\kappa_X:X\longrightarrow X''$ is $p$-completely contractive, and it is $p$-completely isometric if and only if $X$ is a $p$-operator space on an $L^p$ space~\cite[Proposition~4.4]{Daws2010}.

\begin{definition}\label{def complete quotient}
    Let $X$ and $Y$ be $p$-operator spaces. A $p$-completely contractive linear map $u:X\longrightarrow Y$ is called a
    \emph{complete quotient map} if, for every $n\in\mathbb{N}$, the map $u_{n}:M_{n}\left(X\right)\longrightarrow M_{n}\left(Y\right)$
    is a metric quotient map. Equivalently, for every $y\in M_{n}\left(Y\right)$ and every $\varepsilon>0$, there exists $x\in M_{n}\left(X\right)$ such that
    \[
        u_{n}\left(x\right)=y,\qquad
        \left\|x\right\|_{n}<\left\|y\right\|_{n}+\varepsilon.
    \]
    Thus $u$ is a complete quotient map if and only if the induced map
    \[
        X/\ker u\longrightarrow Y
    \]
    is a $p$-completely isometric isomorphism.
    Equivalently, $u_{n}$ maps the open unit ball of $M_{n}\left(X\right)$ onto the open unit ball of $M_{n}\left(Y\right)$ for every $n\in\mathbb{N}$.
\end{definition}

The same matrix-norm viewpoint applies to bilinear maps, as follows.

\begin{definition}\label{cb bilinear}
    Let $X$, $Y$ and $W$ be three $p$-operator spaces and let $\left(\cdot, \cdot\right): X \times Y \longrightarrow W$ be a bilinear map. Then for each $n\in \mathbb{N}$, the bilinear map $\left(\cdot, \cdot\right)$ induces a bilinear map $\left(\cdot, \cdot\right)_{n}:M_{n}\left(X\right) \times M_{n}\left(Y\right) \longrightarrow M_{n}\left(W\right)$ according to the formula
    $$\left(x, y\right)_{n}=\left ( \sum\limits_{k=1}^{n} \left ( x_{ik}, y_{kj}\right ) \right )_{i,j},$$
    where $x=\left ( x_{ij}\right ) \in M_{n}\left(X\right)$ and $y=\left ( y_{ij}\right ) \in M_{n}\left(Y\right)$. If each of the $\left(\cdot, \cdot\right)_{n}$ is bounded and $\sup _{n}\left\|\left(\cdot, \cdot\right)_{n}\right\|$ is finite, then we say that $\left(\cdot, \cdot\right)$ is \emph{$p$-completely bounded} and we call this supremum the pcb-norm of $\left(\cdot, \cdot\right)$, denoting it by $\left\|\left(\cdot, \cdot\right)\right\|_{pcb}$. We say that $\left(\cdot, \cdot\right)$ is \emph{$p$-completely contractive} if $\left\|\left(\cdot, \cdot\right)\right\|_{pcb}\leq 1$.
\end{definition}

The same amplification formula applies to rectangular matrices. More precisely, if $\Psi:X\times Y \longrightarrow W$ is $p$-completely bounded, then for $x\in M_{m,k}\left(X\right)$ and $y\in M_{k,n}\left(Y\right)$,
\[
    \left\|
    \left(
    \sum_{r=1}^{k}\Psi\left(x_{ir},y_{rj}\right)
    \right)_{i,j}
    \right\|
    \leq
    \left\|\Psi\right\|_{pcb}\,\left\|x\right\|\,\left\|y\right\|.
\]
This follows from the square-matrix estimate by adjoining zero rows and columns to $x$ and $y$.

Le Merdy introduced the following \emph{$p$-operator space Haagerup tensor product}~\cite{Factorization_of_p-completely_bounded_multilinear_maps}.
For $v=\left(v_{ir}\right)\in M_{n,k}\left(X\right)$ and $w=\left(w_{rj}\right)\in M_{k,m}\left(Y\right)$, set
\[
    v\odot w=
    \left(\sum_{r=1}^{k}v_{ir}\otimes w_{rj}\right)_{i,j}
    \in M_{n,m}\left(X\otimes Y\right).
\]
For $u\in M_{n}\left(X\otimes Y\right)$, define
\[
    \left\|u\right\|_{h,n}
    =
    \inf\left\{
    \left\|v\right\|\,\left\|w\right\|:
    \begin{array}{l}
        v\in M_{n,k}\left(X\right),\quad w\in M_{k,n}\left(Y\right),\\
        u=v\odot w,\quad k\in\mathbb{N}
    \end{array}
    \right\}.
\]
These norms satisfy the axioms $\mathcal{D}_{\infty}$ and $\mathcal{M}_{p}$. The completion of $X\otimes Y$ with respect to this family of matrix norms is denoted by $X\overset{h_{p}}{\otimes}Y$ and is called the $p$-Haagerup tensor product of $X$ and $Y$.

\begin{proposition}\label{prop bilinear linearization}
    Let $X$, $Y$, and $W$ be $p$-operator spaces, and let $\Psi: X \times Y \longrightarrow W$ be a bilinear map. Then $\Psi$ is $p$-completely bounded if and only if there exists a $p$-completely bounded linear map $\hat{\Psi}: X \overset{h_{p}}{\otimes} Y \longrightarrow W$ such that $\hat{\Psi}\left(x \otimes y\right)=\Psi\left(x, y\right)$ for all $x \in X$ and $y \in Y$. In this case, $\left\|\hat{\Psi}\right\|_{pcb}=\left\|\Psi\right\|_{pcb}$.
\end{proposition}

\begin{proof}
    If $\Psi$ is $p$-completely bounded, its algebraic linearization satisfies
    \[
        \left\|\hat{\Psi}_n\left(v\odot w\right)\right\|
        \leq \left\|\Psi\right\|_{pcb}\left\|v\right\|\left\|w\right\|
    \]
    by the rectangular amplification estimate. Taking the infimum over Haagerup factorizations gives the required extension, with $\left\|\hat{\Psi}\right\|_{pcb}\leq\left\|\Psi\right\|_{pcb}$.

    Conversely, if $\hat{\Psi}$ is $p$-completely bounded, then for $x\in M_n\left(X\right)$ and $y\in M_n\left(Y\right)$,
    \[
        \left\|\Psi_n\left(x,y\right)\right\|
        =\left\|\hat{\Psi}_n\left(x\odot y\right)\right\|
        \leq\left\|\hat{\Psi}\right\|_{pcb}\left\|x\right\|\left\|y\right\|.
    \]
    This gives the reverse inequality.
\end{proof}

For two $p$-operator spaces $X$ and $Y$, consider the injective linear map
\[
    X\otimes Y\longrightarrow CB_p\left(X',Y\right),
    \qquad
    x\otimes y\longmapsto
    \left(f\mapsto f\left(x\right)y\right).
\]
The completion of $X\otimes Y$ with respect to the $p$-operator space structure inherited from $CB_p\left(X',Y\right)$ is denoted by $X\overset{\vee_p}{\otimes}Y$ and is called the \emph{$p$-operator space injective tensor product}
\cite{ALR}.

This tensor product is functorial: if $f:X\longrightarrow X_1$ and $g:Y\longrightarrow Y_1$ are $p$-completely
bounded maps, then $f\otimes g$ extends to a $p$-completely bounded map
\[
    X\overset{\vee_p}{\otimes}Y
    \longrightarrow
    X_1\overset{\vee_p}{\otimes}Y_1
\]
with
\[
    \left\|f\otimes g\right\|_{pcb}
    \leq\left\|f\right\|_{pcb}\left\|g\right\|_{pcb}.
\]
Indeed, under the above realization in spaces of completely bounded maps, $f\otimes g$ is given by $T\mapsto gTf'$, which has the required estimate at every matrix level.

Suppose now that $X\subseteq B\left(L^p\left(\mu\right)\right)$ and $Y\subseteq B\left(L^p\left(\nu\right)\right)$ are $p$-operator spaces on $L^p$ spaces. Their \emph{spatial tensor product}, denoted by $X\otimes_p Y$, is the norm closure of $X\otimes Y$ in
\[
    B\left(L^p\left(\mu\right)\otimes_p L^p\left(\nu\right)\right),
\]
where the matrix norms are inherited from this operator algebra.

In this setting the injective and spatial tensor products are canonically $p$-completely isometrically isomorphic. Indeed, the canonical inclusions
\[
    X\overset{\vee_p}{\otimes}Y
    \longrightarrow
    B\left(L^p\left(\mu\right)\right)\overset{\vee_p}{\otimes}Y
    \longrightarrow
    B\left(L^p\left(\mu\right)\otimes_p L^p\left(\nu\right)\right)
\]
are $p$-completely isometric by~\cite[Proposition~2.8]{jung-jin_lee_conditions_2012} and~\cite[Theorem~3.2]{ALR}, respectively. The range of the composition is precisely $X\otimes_p Y$.

For $p$-operator spaces on $L^p$ spaces, the $p$-injective tensor product is symmetric under the canonical flip, and inclusions of $p$-operator subspaces induce $p$-complete isometries of tensor products~\cite[Remark~2.7(c) and Proposition~2.8] {jung-jin_lee_conditions_2012}.

We shall use the following identifications relating the $p$-injective tensor product and the bidual to finite matrix amplifications.

\begin{lemma}\label{lemma matrix tensor bidual}
    Let $X$ and $Y$ be $p$-operator spaces and let $n\in\mathbb N$.
    \begin{enumerate}
        \item[(1)] There is a canonical $p$-completely isometric isomorphism
        \[
            X\overset{\vee_p}{\otimes}M_n\left(Y\right)
            \cong
            M_n\left(X\overset{\vee_p}{\otimes}Y\right).
        \]

        \item[(2)] If $X$ and $Y$ are $p$-operator spaces on $L^p$ spaces, then there is a canonical $p$-completely isometric isomorphism
        \[
            M_n\left(X\right)\overset{\vee_p}{\otimes}Y
            \cong
            M_n\left(X\overset{\vee_p}{\otimes}Y\right).
        \]

        \item[(3)] If $X$ is a $p$-operator space on an $L^p$ space, then the canonical entrywise identification
        \[
            M_n\left(X''\right)\cong\left(M_n\left(X\right)\right)''
        \]
        is a $p$-completely isometric isomorphism.
    \end{enumerate}
\end{lemma}

\begin{proof}
    For (1), the defining matrix norms on spaces of $p$-completely bounded maps give the $p$-completely isometric identification
    \[
        CB_p\left(X',M_n\left(Y\right)\right)
        =M_n\left(CB_p\left(X',Y\right)\right).
    \]
    Under this identification, $x\otimes\left(y_{ij}\right)$ corresponds to $\left(x\otimes y_{ij}\right)$.
    Taking the closures of the corresponding algebraic tensor products gives (1).

    Assertion (2) follows from (1) and the symmetry of the $p$-injective tensor product for $p$-operator spaces on $L^p$ spaces.

    Assertion (3) is~\cite[Theorem~3.6]{zhao_dong_p_mapping_2014}.
\end{proof}

We now turn from spaces to algebras.
\begin{definition}\label{def SQP algebra}
    A Banach algebra $A$ is called an \emph{$SQ_{p}$ algebra} if it is equipped with a $p$-operator space structure
    for which the multiplication $A\times A\longrightarrow A$ is $p$-completely contractive.
\end{definition}

In particular, $M_{n}\left(A\right)$ is a Banach algebra under matrix multiplication for every $n\in\mathbb{N}$.
We call $A$ a concrete $SQ_{p}$-operator algebra (respectively, an $L^{p}$-operator algebra) if it admits a $p$-completely isometric algebra homomorphism into $B\left(E\right)$ for some $SQ_{p}$ space (respectively, some $L^{p}$ space) $E$.

Every $C^*$-algebra is an $SQ_2$ algebra via its faithful Hilbert space representation.
For every $SQ_p$ space $E$, both $B\left(E\right)$ and $K\left(E\right)$, with their inherited matrix norms, are concrete $SQ_p$-operator algebras.

In our study of $p$-strong Morita equivalence, the algebras will be assumed to have contractive approximate identities.

\begin{definition}\label{def p-operator module}
    Let $A$ be an $SQ_{p}$ algebra. A left \emph{$p$-operator module} over $A$ is a non-degenerate left Banach $A$-module $X$ equipped with a $p$-operator space structure for which the action $A\times X\longrightarrow X$ is $p$-completely contractive. Right $p$-operator modules are defined analogously.

    An $A$-$B$ \emph{$p$-operator bimodule} is a Banach $A$-$B$-bimodule that is a left $p$-operator module over $A$ and a right $p$-operator module over $B$ with respect to the same $p$-operator space structure.
\end{definition}

If $\left(e_{\alpha}\right)$ is a contractive approximate identity for $A$, and $X$ is a left $p$-operator $A$-module, then
\[
    e_{\alpha}x\longrightarrow x
    \qquad \left(x\in X\right).
\]
Indeed, convergence holds on the linear span of $AX$, and hence on $X$ by non-degeneracy and the uniform contractivity of the maps $x\mapsto e_{\alpha}x$. The corresponding assertion holds for right modules.

Let $A$ be an $SQ_p$ algebra, let $X$ be a right $p$-operator $A$-module and $Y$ a left $p$-operator $A$-module. A bilinear map $\psi$ on $X\times Y$ is $A$-balanced if
\[
    \psi\left(xa,y\right)=\psi\left(x,ay\right)
    \qquad\left(x\in X,\ y\in Y,\ a\in A\right).
\]
The \emph{module Haagerup tensor product} is the quotient $p$-operator space
\[
    X\overset{h_p}{\otimes}_A Y
    =\left(X\overset{h_p}{\otimes}Y\right)/\mathcal N,
\]
where $\mathcal N$ is the closed linear span of the elements $xa\otimes y-x\otimes ay$.
Write $x\otimes_A y$ for the image of $x\otimes y$ under the quotient map $Q$.

The canonical bilinear map $\left(x,y\right)\mapsto x\otimes_A y$ is $p$-completely contractive and its range has dense linear span.

\begin{theorem}\label{universal property}
    Every $p$-completely bounded $A$-balanced bilinear map $\psi:X\times Y\longrightarrow W$ into a $p$-operator space $W$ induces a unique $p$-completely bounded linear map
    \[
        \widetilde\psi:
        X\overset{h_p}{\otimes}_A Y
        \longrightarrow W
    \]
    such that $\widetilde\psi\left(x\otimes_A y\right) =\psi\left(x,y\right)$ and $\left\|\widetilde\psi\right\|_{pcb}=\left\|\psi\right\|_{pcb}$.
    This property characterizes the module Haagerup tensor product up to canonical $p$-complete isometry.
\end{theorem}

\begin{proof}
    By Proposition~\ref{prop bilinear linearization}, the unbalanced linearization $\widehat\psi$ has the same $p$-completely bounded norm as $\psi$. By balancing, it vanishes on $\mathcal N$ and hence factors uniquely through $Q$. Since $Q$ is a complete quotient map, the asserted norm equality follows. The characterization follows
    from the universal property and the density of the span of elementary tensors.
\end{proof}

Let $X\otimes_A Y$ denote the algebraic balanced tensor product, that is, the algebraic tensor product $X\otimes Y$ modulo the linear span $\mathcal N_0$ of the elements $xa\otimes y-x\otimes ay$ with $x\in X$, $y\in Y$ and $a\in A$, and let $\mathcal N=\overline{\mathcal N_0}$ be its closure in $X\overset{h_p}{\otimes}Y$, so that $X\overset{h_p}{\otimes}_A Y=\left(X\overset{h_p}{\otimes}Y\right)/\mathcal N$. For $u\in M_n\left(X\otimes_A Y\right)$, the seminorm induced by the canonical map $X\otimes_A Y\longrightarrow X\overset{h_p}{\otimes}_A Y$ is given by
\[
    \left\|u\right\|_{h,n}
    =\inf\bigl\{\left\|v\right\|\left\|w\right\|:v\in M_{n,k}\left(X\right),\ w\in M_{k,n}\left(Y\right),\ u=v\odot_A w,\ k\in\mathbb N\bigr\},
\]
where
\[
    v\odot_A w
    =\left(\sum_{r=1}^k v_{ir}\otimes_A w_{rj}\right)_{i,j}.
\]
Indeed, let $t\in M_n\left(X\otimes Y\right)$ be an algebraic lift of $u$. Under the identification $M_n\left(X\otimes_A Y\right)\cong M_n\left(X\otimes Y\right)/M_n\left(\mathcal N\right)$ given by the quotient $p$-operator space structure, the induced quotient seminorm of $u$ is
\[
    \inf_{z\in M_n\left(\mathcal N\right)}\left\|t+z\right\|_{h,n}
    =\inf_{z\in M_n\left(\mathcal N_0\right)}\left\|t+z\right\|_{h,n},
\]
the equality holding because $M_n\left(\mathcal N_0\right)$ is dense in $M_n\left(\mathcal N\right)$ and $z\mapsto\left\|t+z\right\|_{h,n}$ is continuous. Applying the defining Haagerup factorization formula to the algebraic lifts $t+z$, $z\in M_n\left(\mathcal N_0\right)$, which are precisely the elements of $M_n\left(X\otimes Y\right)$ mapping to $u$, gives the stated formula.

Consequently, after dividing $X\otimes_A Y$ by the null space of its induced seminorm, its completion with respect to these matrix norms is canonically $p$-completely isometric to $X\overset{h_p}{\otimes}_A Y$; we keep the notation $\left\|\cdot\right\|_{h,n}$ for the resulting matrix norms and write $\left\|\cdot\right\|_h=\left\|\cdot\right\|_{h,1}$.

The outer module actions induce $p$-completely contractive actions on the module Haagerup tensor product.
For instance, if $Y$ is an $A$-$B$ $p$-operator bimodule, the right action is given by
\[
    \left(x\otimes_A y\right)b=x\otimes_A\left(yb\right).
\]
It is well defined by the bimodule identities, and complete contractivity follows from
\[
    \left(v\odot_A w\right)b=v\odot_A\left(wb\right),
    \qquad
    \left\|wb\right\|\leq\left\|w\right\|\left\|b\right\|,
\]
for rectangular matrices of compatible sizes, together with the factorization formula above.
Non-degeneracy follows from that of the right action on $Y$. Left actions are treated similarly, and the induced actions commute whenever both are defined.

Likewise, $p$-completely bounded module maps $f:X\longrightarrow X_1$ and $g:Y\longrightarrow Y_1$ induce a map
\[
    f\otimes_A g:
    X\overset{h_p}{\otimes}_A Y
    \longrightarrow
    X_1\overset{h_p}{\otimes}_A Y_1
\]
with $\left\|f\otimes_A g\right\|_{pcb} \leq\left\|f\right\|_{pcb}\left\|g\right\|_{pcb}$, by applying $f$ and $g$ entrywise to factorizations.
In particular, module isomorphisms that are $p$-complete isometries induce $p$-completely isometric isomorphisms.

The following property identifies the module Haagerup tensor product of matrix corners.
It is the module analogue of the identification of $C_{n}\left(X\right)\overset{h}{\otimes}R_{n}\left(Y\right)$ with $M_{n}\left(X\overset{h}{\otimes}Y\right)$ for operator spaces \cite[Proposition~3.5]{david_p_blecher_tensor_1991}.

\begin{proposition}\label{prop amplification}
    Let $A$ be an $SQ_{p}$ algebra, let $X$ be a right $p$-operator $A$-module and let $Y$ be a left $p$-operator $A$-module. Fix $m,n,l\in\mathbb{N}$. Let $M_{n}\left(A\right)$ act on $M_{m,n}\left(X\right)$ on the right and on $M_{n,l}\left(Y\right)$ on the left by matrix multiplication. Define $\Phi:M_{m,n}\left(X\right)\overset{h_{p}}{\otimes}_{M_{n}\left(A\right)}M_{n,l}\left(Y\right)\longrightarrow M_{m,l}\left(X\overset{h_{p}}{\otimes}_{A}Y\right)$ by $\Phi\left(x\otimes_{M_{n}\left(A\right)}y\right)=x\odot_{A} y$ for $x\in M_{m,n}\left(X\right)$ and $y\in M_{n,l}\left(Y\right)$; this is well defined by the universal property of the module Haagerup tensor product. Then $\Phi$ is a $p$-completely isometric isomorphism.
\end{proposition}
\begin{proof}
    Put $E=M_{m,n}\left(X\right)$ and $F=M_{n,l}\left(Y\right)$, and fix $r\in\mathbb{N}$. For $U\in M_r\left(E\overset{h_p}{\otimes}_{M_n\left(A\right)}F\right)$, factor $U_{ij}=\sum_{s=1}^{k}v_{is}\otimes_{M_n\left(A\right)}w_{sj}$ with $v\in M_{r,k}\left(E\right)$ and $w\in M_{k,r}\left(F\right)$, and let $V\in M_{rm,kn}\left(X\right)$ and $W\in M_{kn,rl}\left(Y\right)$ be the matrices with block entries $v_{is}$ and $w_{sj}$. Then $\Phi_r\left(U\right)=V\odot_A W$ and $\left\|v\right\|=\left\|V\right\|$, $\left\|w\right\|=\left\|W\right\|$, and conversely every such pair $V,W$ arises from unique blocks. Hence $\left\|U\right\|=\left\|\Phi_r\left(U\right)\right\|$ by the defining factorization formulas, and $r$ being arbitrary, $\Phi$ is a $p$-complete isometry.
\end{proof}

If $A$ has a contractive approximate identity $\left(e_\alpha\right)$ and $X$ is a left $p$-operator $A$-module, then multiplication induces a $p$-completely isometric isomorphism
\[
    m:A\overset{h_p}{\otimes}_A X
    \longrightarrow X,
    \qquad a\otimes_A x\longmapsto ax.
\]
Indeed, the maps $s_\alpha\left(x\right)=e_\alpha\otimes_A x$ are $p$-completely contractive, by factoring their amplifications through diagonal matrices with entries $e_\alpha$. Since
\[
    s_\alpha m\left(a\otimes_A x\right)
    =e_\alpha a\otimes_A x
    \longrightarrow a\otimes_A x,
\]
density and uniform contractivity give point-norm convergence of $s_\alpha m$ to the identity at every fixed matrix
level. Hence $m$ is $p$-completely isometric, and its range is all of $X$ by non-degeneracy and completeness. Similarly, $X\overset{h_p}{\otimes}_A A\cong X$ for a right $p$-operator $A$-module, via multiplication.
Both identifications respect additional commuting module actions.

The module Haagerup tensor product is associative, in the following sense; the operator space version is~\cite[Theorem~2.6]{blecher_muhly_paulsen_2000}, and we shall need the $SQ_{p}$ form when composing the bimodules of a Morita context.

\begin{theorem}\label{thm associativity}
    Let $A$ and $B$ be $SQ_{p}$ algebras, let $X$ be a right $p$-operator $A$-module, let $Y$ be an $A,B$ $p$-operator bimodule and let $Z$ be a left $p$-operator $B$-module. Then there is a natural $p$-completely isometric isomorphism
    $$
        \left(X\overset{h_{p}}{\otimes}_{A}Y\right)\overset{h_{p}}{\otimes}_{B}Z
        \cong
        X\overset{h_{p}}{\otimes}_{A}\left(Y\overset{h_{p}}{\otimes}_{B}Z\right).
    $$
\end{theorem}

\begin{proof}
    Put $E=X\overset{h_p}{\otimes}_A Y$ and $F=Y\overset{h_p}{\otimes}_B Z$. The trilinear map
    \[
        T\left(x,y,z\right)=x\otimes_A\left(y\otimes_B z\right)
    \]
    is balanced over $A$ and $B$ and satisfies
    \[
        \left\|
        \left(\sum_{r,s}
        T\left(x_{ir},y_{rs},z_{sj}\right)
        \right)_{ij}
        \right\|
        \leq\left\|x\right\|\left\|y\right\|\left\|z\right\|
    \]
    for rectangular matrices of compatible sizes, by complete contractivity of the canonical bilinear maps.

    Linearizing in the first two variables by Theorem~\ref{universal property} gives a $B$-balanced bilinear map
    \[
        S:E\times Z
        \longrightarrow
        X\overset{h_p}{\otimes}_A F.
    \]
    The displayed estimate gives
    \[
        \left\|S_n\left(v\odot_A w,z\right)\right\|
        \leq\left\|v\right\|\left\|w\right\|\left\|z\right\|.
    \]
    Taking the infimum over factorizations and using density shows that $S$ is $p$-completely contractive.
    Its balanced linearization sends $\left(x\otimes_A y\right)\otimes_B z$ to $x\otimes_A\left(y\otimes_B z\right)$.

    Applying the same argument to $\left(x,y,z\right)\mapsto\left(x\otimes_A y\right)\otimes_B z$, linearizing first in the last two variables,
    gives a $p$-completely contractive map in the opposite direction.
    The two maps are inverse on elementary triple tensors and hence on the completed tensor products, and they
    respect the outer module actions.
\end{proof}

We next give a criterion for the pairing maps to be complete quotient maps. The following theorem is a simple generalization of~\cite[Lemma~2.9]{blecher_muhly_paulsen_2000}.

\begin{theorem}\label{lemma2.9}
    Let $A$ and $B$ be $SQ_{p}$ algebras, with $A$ approximately unital. Let $X$ be an $A$-$B$ $p$-operator bimodule, let $Y$ be a left $p$-operator $B$-module, and let $\left(\cdot,\cdot\right):X\times Y\longrightarrow A$
    be a $p$-completely contractive $B$-balanced bilinear map which is an $A$-module map in its first variable. Write
    \[
        \Phi:X\overset{h_{p}}{\otimes}Y
        \longrightarrow A,
        \qquad
        \widetilde{\Phi}:X\overset{h_{p}}{\otimes}_{B}Y
        \longrightarrow A
    \]
    for its unbalanced and balanced linearizations, respectively. The following conditions are equivalent:
    \begin{enumerate}
        \item[(1)] $\Phi$ is a metric quotient map.

        \item[(2)] $\Phi$ is a complete quotient map.

        \item[(3)] There is a two-sided contractive approximate identity $\left(e_{\alpha}\right)$ for $A$ such that, for every $\alpha$, there are $x_{1}^{\alpha},\cdots,x_{n_{\alpha}}^{\alpha} \in X$ and $y_{1}^{\alpha},\cdots,y_{n_{\alpha}}^{\alpha} \in Y$ satisfying
        \[
            e_{\alpha}=\sum_{i=1}^{n_{\alpha}}
            \left(x_{i}^{\alpha},y_{i}^{\alpha}\right),
            \qquad
            \left\|R_{\alpha}\right\|\leq 1,\quad
            \left\|C_{\alpha}\right\|\leq 1,
        \]
        where
        $R_{\alpha}=\left(x_{1}^{\alpha},\cdots,
        x_{n_{\alpha}}^{\alpha}\right)$
        and
        $C_{\alpha}=\left(y_{1}^{\alpha},\cdots,
        y_{n_{\alpha}}^{\alpha}\right)^{t}$.

        \item[(4)] $\widetilde{\Phi}$ is a complete
        quotient map.
    \end{enumerate}
\end{theorem}

\begin{proof}
    \textup{(1)}$\Rightarrow$\textup{(3)}.
    Replacing $\Lambda$ by $\Lambda\times\left(0,1\right)$, ordered increasingly in the first coordinate and decreasingly in the second, and $c_{\left(\lambda_0,\delta\right)}$ by $\left(1-\delta\right)c_{\lambda_0}$, we may assume without loss of generality that the two-sided contractive approximate identity $\left(c_\lambda\right)_{\lambda\in\Lambda}$ is strictly contractive, $\left\|c_\lambda\right\|<1$ for every $\lambda\in\Lambda$.

    Fix $\lambda\in\Lambda$. Since $\left\|c_\lambda\right\|<1$, the metric quotient property of $\Phi$ gives an element of $X\overset{h_{p}}{\otimes}Y$ of norm strictly less than one whose image is $c_\lambda$. By density and contractivity of $\Phi$, we may choose an algebraic tensor $u_\lambda\in X\otimes Y$ with
    \[
        \left\|u_\lambda\right\|_{h,1}<1,
        \qquad
        \left\|\Phi\left(u_\lambda\right)-c_\lambda\right\|<\delta.
    \]
    By the definition of the Haagerup norm, there is a finite factorization $u_\lambda=R_\lambda\odot C_\lambda$ with $\left\|R_\lambda\right\|\left\|C_\lambda\right\|<1$. Rescaling the two factors by reciprocal positive scalars, or taking both factors zero if the tensor is zero, we may assume that each factor has norm strictly less than one.

    Put $e_\lambda=\Phi\left(u_\lambda\right)$. Then $\left\|e_\lambda\right\|\le\left\|u_\lambda\right\|_{h,1}<1$ and $\left\|e_\lambda-c_\lambda\right\|<\delta$. Since $\left(c_\lambda\right)$ is a two-sided approximate identity and $\delta\to0$ along $\Lambda$, for every $a\in A$,
    \[
        \left\|e_\lambda a-a\right\|\le\left\|e_\lambda-c_\lambda\right\|\,\left\|a\right\|+\left\|c_\lambda a-a\right\|\longrightarrow0,
    \]
    and similarly $\left\|a e_\lambda-a\right\|\to0$. Thus $\left(e_\lambda\right)$ is a two-sided contractive approximate identity of the required form (3).

    \textup{(3)}$\Rightarrow$\textup{(2)}.
    For each $\alpha$ define
    \[
        s_{\alpha}:A\longrightarrow
        X\overset{h_{p}}{\otimes}Y,
        \qquad
        s_{\alpha}\left(a\right)=\sum_{i=1}^{n_{\alpha}}
        ax_{i}^{\alpha}\otimes y_{i}^{\alpha}.
    \]
    Complete contractivity of the left action of $A$ on $X$ and the Haagerup norm estimate give
    \[
        \left\|s_{\alpha}\left(a\right)\right\|_{h}
        \leq \left\|a\right\|\left\|R_{\alpha}\right\|\left\|C_{\alpha}\right\|
        \leq \left\|a\right\|,
    \]
    so $s_{\alpha}$ is $p$-completely contractive. Moreover, $\Phi\left(s_{\alpha}\left(a\right)\right)=ae_{\alpha}$ for $a\in A$.

    We first prove that $\Phi$ is a quotient map. Given $a\in A$ and $\varepsilon>0$, set $b_{1}=a$. Inductively choose $\alpha_{j}$ so that, putting
    \[
        t_{j}=s_{\alpha_{j}}\left(b_{j}\right),
        \qquad
        b_{j+1}=b_{j}-\Phi\left(t_{j}\right),
    \]
    we have $\left\|b_{j+1}\right\|<2^{-j}\varepsilon$. Then $\left\|t_{j}\right\|_{h}\leq\left\|b_{j}\right\|$, so the series $t=\sum_{j=1}^{\infty}t_{j}$
    converges in $X\overset{h_{p}}{\otimes}Y$ and
    \[
        \left\|t\right\|_{h}<\left\|a\right\|+\varepsilon,
        \qquad
        \Phi\left(t\right)
        =\lim_{N\to\infty}\left(a-b_{N+1}\right)=a.
    \]
    Thus $\Phi$ is a quotient map.

    The complete quotient assertion follows from the quotient assertion applied to the space $M_n\left(X\overset{h_p}{\otimes}_B Y\right)$, with $\{e_\alpha\}$ replaced by the approximate identity of $M_n\left(A\right)$ consisting of the diagonal matrices with diagonal entries $e_\alpha$, using the $p$-completely isometric identification
    \[
        M_n\left(X\overset{h_p}{\otimes}_B Y\right)
        \cong C_n\left(X\right)\overset{h_p}{\otimes}_B R_n\left(Y\right)
    \]
    of Proposition~\ref{prop amplification}. Since $n$ was arbitrary, $\Phi$ is a complete quotient map.

    \textup{(2)}$\Rightarrow$\textup{(4)}$\Rightarrow$\textup{(1)}.
    Let $Q:X\overset{h_{p}}{\otimes}Y\longrightarrow X\overset{h_{p}}{\otimes}_{B}Y$ be the canonical complete quotient map. Then $\Phi=\widetilde{\Phi}Q$. If $\Phi$ is a complete quotient map, its almost norm-preserving matrix lifts descend under $Q$ to such lifts for $\widetilde{\Phi}$. Conversely, the composition of complete quotient maps is a complete quotient map, hence in particular a metric quotient map.
\end{proof}

\begin{corollary}\label{cor unital criterion}
    Let $A,B,X,Y$ and $\left(\cdot,\cdot\right)$ be as in Theorem~\ref{lemma2.9}, and suppose in addition that $A$ is unital. Then the conditions of Theorem~\ref{lemma2.9} are also equivalent to the following: for every $\varepsilon>0$ there is a finite sum
    \[
        1_{A}=\sum_{i=1}^{n}\left(x_{i},y_{i}\right)
    \]
    with
    \[
        \left\|\left(x_{1},\cdots,x_{n}\right)\right\|
        \left\|\left(y_{1},\cdots,y_{n}\right)^{t}\right\|<1+\varepsilon.
    \]
\end{corollary}

\begin{proof}
    Since $A$ is unital, any contractive approximate identity $\left(e_{\alpha}\right)$ converges in norm to $1_{A}$. Given $\varepsilon>0$, choose $e_{\alpha}$ as in condition (3) of Theorem~\ref{lemma2.9} sufficiently close to $1_{A}$ that $e_{\alpha}$ is invertible and $\left\|e_{\alpha}^{-1}\right\|<1+\varepsilon$. Replacing each $x_{i}^{\alpha}$ by $e_{\alpha}^{-1}x_{i}^{\alpha}$ gives
    \[
        1_{A}=e_{\alpha}^{-1}e_{\alpha}
        =\sum_{i}\left(e_{\alpha}^{-1}x_{i}^{\alpha},y_{i}^{\alpha}\right),
    \]
    and the product of the norms of the row $\left(e_{\alpha}^{-1}x_{1}^{\alpha},\cdots,e_{\alpha}^{-1}x_{n_\alpha}^{\alpha}\right)$ and the column $\left(y_{1}^{\alpha},\cdots,y_{n_\alpha}^{\alpha}\right)^{t}$ is strictly less than $1+\varepsilon$.

    Conversely, given such a sum with $\varepsilon\in\left(0,1\right)$, we may rescale $x_i^\varepsilon\mapsto s x_i^\varepsilon$ and $y_i^\varepsilon\mapsto s^{-1}y_i^\varepsilon$, using
    \[
        \left\|\left(x_1^\varepsilon,\cdots,x_n^\varepsilon\right)\right\|\,
        \left\|\left(y_1^\varepsilon,\cdots,y_n^\varepsilon\right)^t\right\|<1+\varepsilon,
    \]
    so that
    \[
        \left\|\left(\left(1+\varepsilon\right)^{-1}x_1^\varepsilon,\cdots,\left(1+\varepsilon\right)^{-1}x_n^\varepsilon\right)\right\|\le1,
        \qquad
        \left\|\left(y_1^\varepsilon,\cdots,y_n^\varepsilon\right)^t\right\|\le1.
    \]
    Then
    \[
        e_{\varepsilon}=\sum_{i}\left(\left(1+\varepsilon\right)^{-1}x_i^\varepsilon,y_i^\varepsilon\right)=\left(1+\varepsilon\right)^{-1}1_{A}
    \]
    satisfies $\left\|e_\varepsilon\right\|<1$, and $\left(e_\varepsilon\right)_{\varepsilon\in\left(0,1\right)}$ is a two-sided contractive approximate identity for $A$. Thus (3) holds, which completes the proof.
\end{proof}

\subsection{Balanced pairings and Banach pairs}
Let $B$ be a Banach algebra, $E$ a right Banach $B$-module and $F$ a left Banach $B$-module. A bilinear map $\psi$ on $E\times F$ is $B$-balanced if $\psi\left(eb,f\right)=\psi\left(e,bf\right)$ for all $e\in E$, $f\in F$ and $b\in B$.

The balanced projective tensor product $E\hat{\otimes}_B F$ is the quotient of $E\hat{\otimes}F$ by the closed linear span of the elements
\[
    eb\otimes f-e\otimes bf
    \qquad\left(e\in E,\ f\in F,\ b\in B\right).
\]
Every bounded $B$-balanced bilinear map $\psi$ induces a unique bounded linear map $\hat\psi$ on $E\hat{\otimes}_B F$ with $\hat\psi\left(e\otimes_B f\right)=\psi\left(e,f\right)$ and $\left\|\hat\psi\right\|=\left\|\psi\right\|$.

\begin{definition}\cite{Paravicini_Morita_equivalences_and_KK-theory_for_Banach_algebras}
    Let $B$ be a Banach algebra. A \emph{Banach $B$-pair} is a pair $E=\left(E^{<},E^{>}\right)$ such that
    \begin{enumerate}
        \item[(1)] $E^{<}$ is a left Banach $B$-module with contractive module action;
        \item[(2)] $E^{>}$ is a right Banach $B$-module with contractive module action;
        \item[(3)] there is a contractive $\mathbb{C}$-bilinear map
        $$
            \left\langle\cdot,\cdot\right\rangle:E^{<}\times E^{>}\longrightarrow B
        $$
        such that
        $$
            \left\langle be^{<},e^{>}\right\rangle=b\left\langle e^{<},e^{>}\right\rangle,
            \qquad
            \left\langle e^{<},e^{>}b\right\rangle=\left\langle e^{<},e^{>}\right\rangle b
        $$
        for all $e^{<}\in E^{<}$, $e^{>}\in E^{>}$, and $b\in B$.
    \end{enumerate}
\end{definition}

For example, if $H$ is a right Hilbert $B$-module over a $C^*$-algebra $B$, then $\left(\overline H,H\right)$ is a Banach $B$-pair, where $\overline H$ is the conjugate Banach space with left action $b\cdot\overline x=\overline{xb^*}$ and pairing
\[
    \langle\overline x,y\rangle
    =\langle x,y\rangle_H.
\]

\section{Morita equivalence for Banach algebras}
\label{sec banach morita}
In this section, Morita equivalence means Morita equivalence of non-degenerate Banach algebras in the sense of Lafforgue~\cite{Lafforgue_unpublished_note}, as developed by Paravicini~\cite{Paravicini_Morita_equivalences_and_KK-theory_for_Banach_algebras}.
We study its structural invariants and give counterexamples to the preservation of several homological and approximation properties.

\subsection{The Morita context}

\begin{definition}[{\cite{Paravicini_Morita_equivalences_and_KK-theory_for_Banach_algebras}}]
    \label{weak morita}
    Let $A$ and $B$ be non-degenerate Banach algebras. A \emph{Morita equivalence} between $A$ and $B$ is a pair $\left(\,_{B}E^{<}_{A},\,_{A}E^{>}_{B}\right)$ satisfying the following conditions:
    \begin{enumerate}
        \item[(1)] There is a contractive $A$-balanced bilinear map
        $$
            \left\langle\cdot,\cdot\right\rangle_{B}:E^{<}\times E^{>}\longrightarrow B
        $$
        such that $\left(E^{<},E^{>}\right)$ is a $B$-pair.
        \item[(2)] There is a contractive $B$-balanced bilinear map
        $$
            \left\langle\cdot,\cdot\right\rangle_{A}:E^{>}\times E^{<}\longrightarrow A
        $$
        such that $\left(E^{>},E^{<}\right)$ is an $A$-pair.
        \item[(3)] The pairings satisfy
        $$
            \left\langle e^{<},e^{>}\right\rangle_{B}f^{<}
            =e^{<}\left\langle e^{>},f^{<}\right\rangle_{A},
            \qquad
            f^{>}\left\langle e^{<},e^{>}\right\rangle_{B}
            =\left\langle f^{>},e^{<}\right\rangle_{A}e^{>}
        $$
        for all $e^{<},f^{<}\in E^{<}$ and $e^{>},f^{>}\in E^{>}$.
        \item[(4)] The pairs $\left(E^{<},E^{>}\right)$ and $\left(E^{>},E^{<}\right)$ are full and non-degenerate. That is, the linear spans of $\left\langle E^{<},E^{>}\right\rangle_{B}$ and $\left\langle E^{>},E^{<}\right\rangle_{A}$ are dense in $B$ and $A$, respectively, and all module actions are non-degenerate.
    \end{enumerate}
    The algebras $A$ and $B$ are called Morita equivalent if there is a Morita equivalence between them.
\end{definition}

\begin{example}\label{rem isomorphic morita}
    Suppose that $A$ and $B$ are Banach algebras with bounded approximate identities and that $\varphi:A\longrightarrow B$ is a bounded algebra isomorphism.

    Let $E^{>}=A$ and $E^{<}=A$ as linear spaces, equipped with the equivalent norms
    \[
        \left\|x\right\|_{>}
        =
        \max\left\{
        \left\|x\right\|,
        \sup_{\left\|b\right\|\leq1}
        \left\|x\varphi^{-1}\left(b\right)\right\|
        \right\}
    \]
    and
    \[
        \left\|y\right\|_{<}
        =
        M\max\left\{
        \left\|y\right\|,
        \sup_{\left\|b\right\|\leq1}
        \left\|\varphi^{-1}\left(b\right)y\right\|
        \right\},
    \]
    respectively, where $M=\max\{1,\left\|\varphi\right\|\}$.

    Equip $E^{>}$ and $E^{<}$ with the usual $A$-module actions and the $B$-module actions given by
    \[
        x\cdot b=x\varphi^{-1}\left(b\right),
        \qquad
        b\cdot y=\varphi^{-1}\left(b\right)y.
    \]
    All four module actions are contractive with respect to the indicated norms. The pairings
    \[
        \langle y,x\rangle_B=\varphi\left(yx\right),
        \qquad
        \langle x,y\rangle_A=xy
    \]
    are also contractive. The compatibility identities follow from associativity, and fullness and non-degeneracy follow from the existence of bounded approximate identities.

    Thus $A$ and $B$ are Morita equivalent in the sense of Lafforgue.
\end{example}

The definition also recovers the classical equivalence for $C^{*}$-algebras.
\begin{example}
    If two $C^{*}$-algebras $A$ and $B$ are strongly Morita equivalent in the sense of Rieffel, then they are Morita equivalent as Banach algebras in the sense of Lafforgue.
\end{example}

\begin{example}\label{example K(H) morita C}
    For any non-zero Banach space $X$, the algebra $\mathcal F\left(X\right)$ of approximable operators on $X$ is Morita equivalent to $\mathbb C$ in the sense of Lafforgue.
    Take $E^{>}=X$ and $E^{<}=X'$ with the natural module actions and pairings
    \[
        \langle x,f\rangle_{\mathcal F\left(X\right)}
        =x\otimes f,\qquad
        \langle f,x\rangle_{\mathbb C}
        =f\left(x\right).
    \]
    The Morita context conditions follow from the elementary properties of rank-one operators.

    In particular, for a Hilbert space $H$, we have $\mathcal F\left(H\right)=K\left(H\right)$, so $K\left(H\right)$ and $\mathbb C$ are Morita equivalent whenever $H\neq\{0\}$.
\end{example}

The following example shows that the definition applies to Banach algebras arising in coarse geometry as well.
\begin{example}\label{ex coarse banach}
    Let $X$ be a metric space with bounded geometry. For every $1\leq p<\infty$, the Banach algebras $B^{p}_{u}\left(X\right)$ and $UB^{p}\left(X\right)$ are Morita equivalent as Banach algebras in the sense of Lafforgue~\cite{Chung}. For $1<p<\infty$, they are in fact $p$-strongly Morita equivalent as $SQ_{p}$ algebras, which is Theorem~\ref{thm coarse morita} in Subsection~\ref{sec coarse}.
\end{example}
One important consequence is the invariance of K-theory.
\begin{theorem}[{\cite{Paravicini_Morita_equivalences_and_KK-theory_for_Banach_algebras}}]
    If $A$ and $B$ are Morita equivalent non-degenerate Banach algebras, then
    \[
        K_*\left(A\right)\cong K_*\left(B\right).
    \]
\end{theorem}

\subsection{Induction of Banach algebra structures}

Let $\left(E^{<},E^{>}\right)$ be a Morita equivalence between Banach algebras $A$ and $B$. For brevity, write $X=E^{>}$ and $Y=E^{<}$. For a closed two-sided ideal $J$ of $B$, set
\[
    Ind^A_B\left(J\right)=
    \{a\in A:\langle y,ax\rangle_B\in J
    \text{ for all }x\in X,\ y\in Y\}.
\]
This is a closed two-sided ideal of $A$, by continuity and the bimodule identities. The map $Ind^A_B$ preserves inclusions and arbitrary intersections.

Throughout this subsection, irreducible representations are understood to be non-zero bounded representations on non-zero Banach spaces. A primitive ideal is the kernel of an algebraically irreducible representation.

\begin{theorem}\label{induced primitive ideal}
    If $\pi:B\longrightarrow B\left(V\right)$ is algebraically (respectively, topologically) irreducible, then $Ind^A_B\left(\ker\pi\right)$ is the kernel of an algebraically (respectively, topologically) irreducible representation of $A$.
\end{theorem}

\begin{proof}
    For $x\in X$ and $v\in V$, define $T_{x,v}\in B\left(Y,V\right)$ by
    \[
        T_{x,v}\left(y\right)=\pi\left(\langle y,x\rangle_B\right)v.
    \]
    Let
    \[
        W_0=\operatorname{span}
        \{T_{x,v}:x\in X,\ v\in V\}
    \]
    and $W=\overline{W_0}$ in $B\left(Y,V\right)$.
    Fullness and $\pi\neq0$ imply that $W_0\neq0$. The formula $\left(aT\right)\left(y\right)=T\left(ya\right)$ defines a bounded action of $A$ on $W$, leaving $W_0$ invariant, since $aT_{x,v}=T_{ax,v}$. Every $T\in W$ is $B$-linear, and the Morita identities give
    \[
        \langle x,y\rangle_A T=T_{x,T\left(y\right)}.
    \]

    The subspace of vectors annihilated by $\pi\left(B\right)$ is closed and invariant, hence zero.
    Thus, for every non-zero $v\in V$, the orbit $\pi\left(B\right)v$ equals $V$ in the algebraic case and is dense in $V$ in the topological case.

    Given $0\neq T\in W$, choose $y_0\in Y$ with $T\left(y_0\right)\neq0$. Since
    \[
        \langle x,by_0\rangle_A T
        =T_{x,\pi\left(b\right)T\left(y_0\right)}
        \qquad\left(b\in B\right),
    \]
    it follows that $AT=W_0$ for every non-zero $T\in W_0$ in the algebraic case, and $\overline{AT}=W$ for every non-zero $T\in W$ in the topological case.

    In the topological case, $W$ therefore gives a bounded topologically irreducible representation of $A$. In the algebraic case, fix $0\neq T_0\in W_0$. The map $a\mapsto aT_0$ identifies $W_0$ algebraically with $A/L$, where
    \[
        L=\{a\in A:aT_0=0\}
    \]
    is a closed left ideal. The left multiplication representation on the Banach space $A/L$ is then algebraically irreducible.

    In either case, the kernel consists precisely of the $a\in A$ for which $aT_{x,v}=0$ for all $x\in X$ and $v\in V$.
    By the definition of $T_{x,v}$ and covariance, this is equivalent to $\pi\left(\langle y,ax\rangle_B\right)=0$ for all $x\in X$ and $y\in Y$, which proves the assertion.
\end{proof}

\begin{remark}\label{rem only primitive}
    For every closed two-sided ideal $J$ of $B$,
    \[
        Ind^B_A\left(Ind^A_B\left(J\right)\right)
        =\{b\in B:BbB\subseteq J\}.
    \]
    Indeed, the Morita identities give
    \[
        \langle u,\langle x,by\rangle_A v\rangle_B
        =\langle u,x\rangle_B
        b\langle y,v\rangle_B
    \]
    for $u,y\in Y$ and $x,v\in X$.
    Thus membership in the double-induced ideal is equivalent to $B_0bB_0\subseteq J$, where $B_0=\operatorname{span}\langle Y,X\rangle_B$.
    Fullness and closedness of $J$ give the formula.

    In particular, $J\subseteq Ind^B_A\left(Ind^A_B\left(J\right)\right)$. If $B$ has a bounded approximate identity, the reverse inclusion follows by applying it on both sides of $b$. Without this hypothesis the inclusion can be strict, as Example~\ref{ex no bai order} shows.
\end{remark}

\begin{corollary}\label{cor primitive homeomorphism}
    The map $Ind^A_B$ restricts to a homeomorphism $\operatorname{Prim}\left(B\right)\longrightarrow \operatorname{Prim}\left(A\right)$ for the hull-kernel topologies.
\end{corollary}

\begin{proof}
    By Theorem~\ref{induced primitive ideal}, both induction maps preserve primitivity. If $J=\ker\pi$ is primitive and
    $BbB\subseteq J$, then
    \[
        \pi\left(B\right)\pi\left(b\right)\pi\left(B\right)V=0.
    \]
    Since $\pi$ is non-zero and algebraically irreducible, $\pi\left(B\right)V=V$ and no non-zero vector is annihilated by $\pi\left(B\right)$.
    Hence $\pi\left(b\right)=0$, so $b\in J$.

    Remark~\ref{rem only primitive} and symmetry show that the two maps are inverse on primitive ideals. They are continuous in the hull-kernel topologies because both preserve inclusions and arbitrary intersections of ideals.
\end{proof}

For Banach algebras with bounded approximate identities, the correspondence extends to all closed two-sided ideals, generalizing the $C^*$-algebraic ideal correspondence~\cite[Proposition~3.24]{Raeburn_continuous-trace}.

\begin{remark}\label{induce of ideal}
    Suppose that $A$ has a bounded approximate identity. For every closed ideal $J$ of $B$,
    \[
        Ind^A_B\left(J\right)=
        \overline{\operatorname{span}}
        \{\langle xb,y\rangle_A:
        x\in E^{>},\ y\in E^{<},\ b\in J\}.
    \]
    Indeed, the inclusion from right to left follows from the Morita identities, since
    \[
        \langle u,\langle xb,y\rangle_A v\rangle_B
        =\langle u,x\rangle_B b\langle y,v\rangle_B
        \in J
    \]
    for $u\in E^{<}$ and $v\in E^{>}$.

    For the converse, let $a\in Ind^A_B\left(J\right)$. For $x,v\in E^{>}$ and $y,u\in E^{<}$,
    \[
        \langle x,y\rangle_A a\langle v,u\rangle_A
        =\langle x\langle y,av\rangle_B,u\rangle_A,
    \]
    which belongs to the closed linear span on the right-hand side. By fullness, the same is true of every element of $AaA$. The bounded approximate identity of $A$ then gives the desired inclusion.
\end{remark}

The following result was established in~\cite {chung2026moritainductionpreservationgeometric}.

\begin{theorem}\label{order isomorphism}
    If $A$ and $B$ have bounded approximate identities, then
    \[
        Ind^A_B:\mathcal I\left(B\right)\longrightarrow
        \mathcal I\left(A\right)
    \]
    is an order isomorphism with inverse $Ind^B_A$.
\end{theorem}

\begin{proof}
    By Remark~\ref{rem only primitive}, the two induction maps are mutually inverse. Both preserve inclusions.
\end{proof}

\begin{corollary}\label{cor radical correspondence}
    Let $A$ and $B$ be Banach algebras and let $\left(E^{<},E^{>}\right)$ be a Morita equivalence between them in the sense of Lafforgue. Then
    $$
        Ind^{A}_{B}\left(\operatorname{rad}\left(B\right)\right)=\operatorname{rad}\left(A\right).
    $$
    If in addition $A$ and $B$ have bounded approximate identities, then $A$ is Jacobson semisimple if and only if $B$ is.
\end{corollary}
\begin{proof}
    Since the Jacobson radical is the intersection of all primitive ideals, Corollary~\ref{cor primitive homeomorphism}
    and preservation of arbitrary intersections give the asserted identity.

    If both algebras have bounded approximate identities, Theorem~\ref{order isomorphism} gives $Ind^A_B\left(0\right)=0$ and injectivity, yielding the last assertion.
\end{proof}

The bounded approximate identity hypothesis in Theorem~\ref{order isomorphism} cannot be omitted in general.
\begin{example}\label{ex no bai order}
    Let
    \[
        A=
        \left\{
        \begin{pmatrix}a&b\\0&0\end{pmatrix}
        :a,b\in\mathbb C
        \right\},
        \qquad
        I=
        \left\{
        \begin{pmatrix}0&b\\0&0\end{pmatrix}
        :b\in\mathbb C
        \right\},
    \]
    with matrix multiplication and norm $\left\|\begin{pmatrix}a&b\\0&0\end{pmatrix} \right\|=|a|+|b|$.

    The algebra $A$ has a left identity but no right approximate identity, since $IA=0$. It is Morita equivalent to itself via
    $\left(A,A\right)$ with multiplication pairings, since $A^2=A$.

    Its closed two-sided ideals are $0,I,A$. For this context,
    \[
        Ind^A_A\left(J\right)=\{c\in A:AcA\subseteq J\}.
    \]
    Since $AcA=0$ for $c\in I$ and $AcA=A$ otherwise, we obtain
    \[
        Ind^A_A\left(0\right)=Ind^A_A\left(I\right)=I,
        \qquad
        Ind^A_A\left(A\right)=A.
    \]
    Thus coefficient induction is neither injective nor surjective in general.
\end{example}

The order isomorphism above preserves prime and semiprime ideals if induction also preserves ideal products. For ideals $I_{1},I_{2}\in\mathcal{I}\left(A\right)$, write $I_{1}I_{2}$ for the closed ideal generated by products $ab$ with $a\in I_{1}$ and $b\in I_{2}$. A proper ideal $I$ is prime if $I_{1}I_{2}\subseteq I$ implies $I_{1}\subseteq I$ or $I_{2}\subseteq I$, and semiprime if $I_{1}^{2}\subseteq I$ implies $I_{1}\subseteq I$. We first prove that induction preserves these products when the algebras have bounded approximate identities.

\begin{proposition}\label{prop ideal product}
    Let $A$ and $B$ be Banach algebras with bounded approximate identities, and let $\left(E^{<},E^{>}\right)$ be a Morita equivalence between them in the sense of Lafforgue. Then for all $J_{1},J_{2}\in\mathcal{I}\left(B\right)$,
    $$
        Ind^{A}_{B}\left(J_{1}J_{2}\right)=Ind^{A}_{B}\left(J_{1}\right)\,Ind^{A}_{B}\left(J_{2}\right),
    $$
    where both sides are closed linear spans.
\end{proposition}

\begin{proof}
    Write $X=E^{>}$ and $Y=E^{<}$.
    By Remark~\ref{induce of ideal}, $Ind^A_B\left(J_i\right)$ is the closed linear span of the elements $\langle xj_i,y\rangle_A$, where $x\in X$, $y\in Y$ and $j_i\in J_i$. The Morita identities give
    \[
        \langle xj_1,y\rangle_A
        \langle vj_2,u\rangle_A
        =
        \langle xj_1\langle y,v\rangle_Bj_2,u\rangle_A
    \]
    for $x,v\in X$, $y,u\in Y$ and $j_i\in J_i$. By fullness and the existence of a bounded approximate identity for $B$,
    \[
        \overline{\operatorname{span}}
        \bigl(J_1\langle Y,X\rangle_BJ_2\bigr)
        =J_1J_2.
    \]
    Taking closed linear spans in the preceding identity and applying Remark~\ref{induce of ideal} to $J_1J_2$ gives the desired equality.
\end{proof}

\begin{corollary}\label{cor prime preservation}
    Let $A$ and $B$ be Banach algebras with bounded approximate identities, and let $\left(E^{<},E^{>}\right)$ be a Morita equivalence between them in the sense of Lafforgue. An ideal $J$ of $B$ is prime if and only if $Ind^{A}_{B}\left(J\right)$ is prime in $A$. The same holds with \emph{semiprime} in place of \emph{prime}.
\end{corollary}
\begin{proof}
    By Theorem~\ref{order isomorphism} and Proposition~\ref{prop ideal product}, induction is an order isomorphism preserving closed ideal products in both directions. The defining conditions for prime and semiprime ideals are therefore preserved.
\end{proof}

It is well known that if two $C^{*}$-algebras $A$ and $B$ are strongly Morita equivalent, then their centers are isomorphic. The following result shows that a similar result holds for Banach algebras.

\begin{theorem}\label{center}
    If $A$ and $B$ are unital Banach algebras that are Morita equivalent in the sense of Lafforgue, then their centers are boundedly isomorphic.
\end{theorem}
\begin{proof}
    By fullness, the linear span of $\langle E^{<},E^{>}\rangle_B$ is a dense two-sided ideal of $B$. Since $B$ is unital,
    this ideal contains an invertible element and hence contains $1_B$. Choose a finite decomposition
    \[
        1_B=\sum_{i=1}^{n}
        \langle y_i,x_i\rangle_B,
        \qquad
        y_i\in E^{<},\quad x_i\in E^{>}.
    \]
    For $a\in Z\left(A\right)$ put
    \[
        \theta\left(a\right)=\sum_{i=1}^{n}\langle y_i,ax_i\rangle_B.
    \]
    The map $\theta$ is bounded, and the Morita identities give
    \[
        x\theta\left(a\right)
        =\sum_i\langle x,y_i\rangle_A ax_i
        =a\sum_i\langle x,y_i\rangle_A x_i
        =ax
    \]
    for every $x\in E^{>}$.

    The right action of $B$ on $E^{>}$ is faithful: if $E^{>}b=0$, then $\langle y,x\rangle_Bb=0$ for every $y,x$,
    so fullness gives $Bb=0$, and hence $b=0$.
    Consequently, the relation $x\theta\left(a\right)=ax$ uniquely determines $\theta\left(a\right)$.
    It follows that $\theta$ is multiplicative and unital, and for $b\in B$,
    \[
        x\theta\left(a\right)b=axb=xb\theta\left(a\right),
    \]
    so $\theta\left(a\right)\in Z\left(B\right)$.

    By the analogous construction using a finite decomposition of $1_A$, there is a bounded homomorphism $\rho:Z\left(B\right)\longrightarrow Z\left(A\right)$ satisfying $\rho\left(b\right)x=xb$ for $x\in E^{>}$.
    Faithfulness of the left $A$-action and the right $B$-action shows that $\rho$ and $\theta$ are mutually inverse.
    Thus $\theta:Z\left(A\right)\longrightarrow Z\left(B\right)$ is a bounded algebra isomorphism.
\end{proof}

\begin{corollary}\label{cor commutative isomorphism l}
    If $A$ and $B$ are commutative unital Banach algebras that are Morita equivalent in the sense of Lafforgue, then they are bounded isomorphic.
\end{corollary}

\subsection{Properties not preserved by Morita equivalence}\label{sec not preserved}
By Theorem~\ref{order isomorphism}, the lattice of closed ideals is a Morita invariant for Banach algebras with bounded approximate identities. Other properties, however, are not invariant, as the examples collected in this subsection show. This is exactly what motivates passing to the finer notion studied in Section~\ref{sec SQP morita}.

\subsubsection{Some homological properties}
Gr{\o}nb{\ae}k's Morita equivalence~\cite{gronbaek_morita_1995} is formulated for Banach algebras with bounded approximate identities. It requires the pairings of a Morita context to induce surjective maps on the completed balanced projective tensor products. In contrast, Definition~\ref{weak morita} requires only that the linear spans of the ranges of the pairings be dense. Even for algebras with bounded approximate identities, the latter notion is strictly weaker.

For a Banach algebra $A$ and a Banach $A$-bimodule $M$, let $H_n^b\left(A,M\right)$ denote the homology of the Hochschild complex with chain spaces $M\hat\otimes A^{\hat\otimes n}$ (with $M$ in degree zero) and the usual
Hochschild boundary maps~\cite[Definition~2.2]{gourdeau_gronbaek_white_2011}.
We equip it with the quotient seminorm and write $H_n^b\left(A\right)=H_n^b\left(A,A\right)$.

Gr{\o}nb{\ae}k proves that a full Morita context $\left(A,B,Q,P,\left(\cdot,\cdot\right),[\cdot,\cdot]\right)$ between Banach algebras with bounded approximate identities induces isomorphisms
\[
    H_n^b\left(A,M\right)
    \cong
    H_n^b\left(B,P\hat\otimes_A M\hat\otimes_A Q\right)
\]
of seminormed spaces for every non-degenerate Banach $A$-bimodule $M$~\cite[Theorem~6.2]{gronbaek_morita_1995}. In particular, $H_n^b\left(A\right)\cong H_n^b\left(B\right)$.

For the counterexample below, we need only degree zero:
\[
    H_0^b\left(A\right)=A/\operatorname{im} b_1,
    \qquad
    b_1\left(a\otimes b\right)=ab-ba,
\]
where $b_1:A\hat\otimes A\longrightarrow A$ is bounded. Here the image is taken without closure.

\begin{example}\label{not-preserve-bounded-hochschild}
    Let $H$ be a separable infinite-dimensional Hilbert space. By Example~\ref{example K(H) morita C},
    $K\left(H\right)$ and $\mathbb{C}$ are Morita equivalent in the sense of Lafforgue. However,
    $H_0^b\left(\mathbb{C}\right)=\mathbb{C}$ whereas $H_0^b\left(K\left(H\right)\right)=0$.

    Indeed, every compact operator is a finite sum of commutators of compact operators~\cite{commutators_ideals_compact}. In particular, the boundary map
    \[
        b_1:K\left(H\right)\hat{\otimes}K\left(H\right)\longrightarrow K\left(H\right),
        \qquad S\otimes T\longmapsto ST-TS,
    \]
    is surjective. Thus bounded Hochschild homology is not preserved by Morita equivalence in the sense of Lafforgue, even for algebras with contractive approximate identities.
\end{example}

Amenability is also preserved by Gr{\o}nb{\ae}k's Morita equivalence~\cite[Corollary~6.5]{gronbaek_morita_1995},
but not by Morita equivalence in the sense of Lafforgue.

\begin{example}\label{not-preserve-amenable}
    Let $1<r,s<\infty$ with $r\neq s$ and $r,s\neq 2$.
    Then $\mathcal{F}\left(\ell^r\oplus\ell^s\right)$ is not amenable~\cite[Theorem~6.9]{Amenability_of_Banach_algebras_of_compact_operators}.
    However, it is Morita equivalent to $\mathbb C$ in the sense of Lafforgue by Example~\ref{example K(H) morita C}.
    Since $\mathbb C$ is amenable, amenability is not preserved under this notion of Morita equivalence.

    Both algebras have bounded approximate identities: for $\mathcal{F}\left(\ell^r\oplus\ell^s\right)$ this follows from the finite-coordinate projections and the corresponding norm convergence on the dual space.
\end{example}

\subsubsection{Approximation properties, primitivity and Jacobson semisimplicity}\label{sec approximate without invariance}\label{sec primitivity semisimplicity}
\begin{definition}\label{def AP}
    A Banach space $X$ has the \emph{approximation property} (AP) if the identity can be approximated uniformly on compact sets by finite-rank operators. It has the \emph{$K$-bounded approximation property} if the approximating operators can be chosen of norm at most $K$, the \emph{metric approximation property} (MAP) if $K=1$ is allowed, and the \emph{bounded approximation property} (BAP) if the bound $K$ is finite.
\end{definition}
\begin{definition}\label{def p-nuclear}
    Let $V$ be a $p$-operator space. We say that $V$ is \emph{$p$-nuclear} if there are nets of completely contractive maps $\phi_{\lambda}:V\longrightarrow M_{n_{\lambda}}$ and $\psi_{\lambda}:M_{n_{\lambda}}\longrightarrow V$ such that $\left ( \psi_{\lambda}\circ\phi_{\lambda}\right )\left(v\right)\to v$ for every $v \in V$.
\end{definition}
\begin{definition}\label{def p-CBAP}
    Let $V$ be a $p$-operator space. We say that $V$ has the \emph{$p$-completely bounded approximation property} ($p$-CBAP) if there is a positive number $K$ such that the identity map $\mathrm{id}_{V}$ on $V$ can be approximated in the point-norm topology by a net $\left(T_{\alpha}\right)$ of finite rank $p$-completely bounded maps on $V$ whose pcb-norms are bounded by $K$, that is, $\left\|T_{\alpha}\right\|_{pcb}\leq K$ for all $\alpha$. If the net can be chosen with $\left\|T_{\alpha}\right\|_{pcb}\leq 1$ for all $\alpha$, we say that $V$ has the \emph{$p$-completely contractive approximation property} ($p$-CCAP).
\end{definition}
\begin{definition}\label{def p-OAP}\label{def strong p-OAP}
    Let $V$ be a $p$-operator space. We say that $V$ has the \emph{$p$-operator space approximation property} ($p$-OAP) if there is a net $\left(T_\alpha\right)$ of finite-rank $p$-completely bounded maps $T_\alpha:V\longrightarrow V$ such that
    \[
        \left(\operatorname{id}_{K\left(\ell^p\right)}\otimes
        T_\alpha\right)\left(u\right)\longrightarrow u
    \]
    in norm for every $u\in K\left(\ell^p\right)\overset{\vee_p}{\otimes}V$.
    The \emph{strong $p$-OAP} is defined in the same way, with $B\left(\ell^p\right)$ in place of $K\left(\ell^p\right)$.
\end{definition}

These are the injective-tensor-product formulations of the approximation properties introduced in~\cite[Section~3]{ALR}. When $V$ is a $p$-operator space on an $L^p$ space, the injective tensor products in the definition may equivalently be replaced by spatial tensor products.

So far the properties were stated for $p$-operator spaces, that is, at all matrix levels at once. Dropping the matrix levels relates them to the approximation properties of the underlying Banach space.

\begin{lemma}\label{lem forgetting p-matrix levels}
    Let $D\subseteq B\left(L^{p}\left(\mu\right)\right)$ be a concrete $L^{p}$-operator algebra. If $D$ is $p$-nuclear or has the $p$-CCAP, then the underlying Banach space of $D$ has the MAP; if $D$ has the $p$-CBAP, then the underlying Banach space of $D$ has the BAP; and if $D$ has the $p$-OAP or the strong $p$-OAP of Definition~\ref{def p-OAP}, then the underlying Banach space of $D$ has the AP.
\end{lemma}

\begin{proof}
    Since $p$-nuclearity implies the $p$-CCAP, the MAP and BAP assertions follow from the fact that uniformly bounded nets of operators converging pointwise in norm converge uniformly on compact sets.

    Suppose that $\left(T_\alpha\right)$ witnesses the $p$-OAP of $D$.
    Given a compact subset $L$ of $D$, choose a norm-null sequence $\left(x_j\right)$ in $D$ whose closed absolutely convex hull contains $L$. By the spatial realization of the $p$-injective tensor product,
    \[
        \left\|\sum_{j=1}^N e_{jj}\otimes x_j\right\|
        =\max_{1\leq j\leq N}\left\|x_j\right\|,
    \]
    where $\left(e_{ij}\right)$ are the standard matrix units on $\ell^p$.
    Thus $u=\sum_j e_{jj}\otimes x_j$ belongs to $K\left(\ell^p\right)\overset{\vee_p}{\otimes}D$, and
    \[
        \begin{aligned}
            \sup_{x\in L}\left\|T_\alpha x-x\right\|
            &\leq\sup_j\left\|T_\alpha x_j-x_j\right\|\\
            &=\left\|\left(\operatorname{id}\otimes T_\alpha\right)\left(u\right)-u\right\|
            \longrightarrow0.
        \end{aligned}
    \]
    Hence $D$ has the AP. The strong $p$-OAP implies the $p$-OAP by injectivity of the $p$-injective tensor
    product applied to $K\left(\ell^p\right)\subseteq B\left(\ell^p\right)$.
\end{proof}

The following examples show that Morita equivalence of Banach algebras in the sense of Lafforgue does not preserve several $p$-operator space approximation properties. The first example establishes failure of $2$-nuclearity preservation even for unital algebras, while the second treats a wider range of approximation properties for every
$1<p<\infty$.
\begin{example}\label{wang-zhu-not-preserve-2-nuclear}
    Morita equivalence of Banach algebras in the sense of Lafforgue does not preserve $2$-nuclearity.
    Indeed, let $z=\operatorname{diag}\left(1,2\right)$ and consider the algebra
    \[
        A=\{\operatorname{diag}\left(a,zaz^{-1}\right):
        a\in M_2\}\subseteq M_4,
    \]
    with its inherited operator space structure. By~\cite[Example~2.7]{WangZhu2026LpCrossedProducts}, $A$ is not $2$-nuclear. However, $A$ is boundedly isomorphic to $M_2$, and hence is Morita equivalent to $M_2$ as a Banach algebra by Example~\ref{rem isomorphic morita}. Since $M_2$ is $2$-nuclear, the assertion follows.
\end{example}

\begin{example}\label{not-preserve-p-nuclear}
    For every $1<p<\infty$, Morita equivalence of
    Banach algebras in the sense of Lafforgue does
    not preserve $p$-nuclearity, the $p$-CCAP, the
    $p$-CBAP, the $p$-OAP or the strong $p$-OAP of
    concrete $L^p$-operator algebras.
\end{example}

\begin{proof}
    We first describe a construction that will also be used in subsequent examples.
    Let $H$ be a non-zero $L^p$ space and let $E\subseteq B\left(H\right)$ be a closed linear subspace.
    Set
    \[
        A_E=
        \left\{
        \begin{pmatrix}
            \lambda I_H&e\\
            0&0
        \end{pmatrix}:
        \lambda\in\mathbb C,\ e\in E
        \right\}
        \subseteq B\left(H\oplus_p H\right).
    \]
    This is a concrete $L^p$-operator algebra. The element
    \[
        p_0=\begin{pmatrix}I_H&0\\0&0\end{pmatrix}
    \]
    is a left identity for $A_E$, and
    \[
        p_0A_Ep_0=\mathbb Cp_0,\qquad
        A_Ep_0A_E=A_E.
    \]
    In particular, $A_E$ is non-degenerate.

    The bimodules $E^{>}=A_Ep_0$ and $E^{<}=p_0A_E$, with the natural actions and pairings given by
    multiplication, form a Morita equivalence between $A_E$ and $\mathbb Cp_0\cong\mathbb C$ in the sense of Definition~\ref{weak morita}. Indeed, both pairings are full, the compatibility identities follow from associativity, and the module actions are non-degenerate since $p_0$ is a left identity for $A_E$.

    The maps
    \[
        j:E\longrightarrow A_E,\qquad
        j\left(e\right)=\begin{pmatrix}0&e\\0&0\end{pmatrix},
    \]
    and
    \[
        r:A_E\longrightarrow E,\qquad
        r\left(\begin{pmatrix}\lambda I_H&e\\0&0\end{pmatrix}\right)
        =e,
    \]
    are $p$-completely contractive and satisfy $rj=\operatorname{id}_E$. Thus $E$ is a $p$-completely contractive retract of $A_E$.

    Now choose a separable Banach space $Z$ without the approximation property, for example a
    suitable closed subspace of $\ell^4$~\cite{Szankowski1978}.
    Choose a sequence $\left(f_j\right)$ in the unit ball of $Z'$ which is norming for $Z$.
    For any $1<p<\infty$, the map
    \[
        Z\longrightarrow B\left(\ell^p\right),\qquad
        z\longmapsto\operatorname{diag}
        \left(f_1\left(z\right),f_2\left(z\right),\cdots\right)
    \]
    is a linear isometry. Let $E$ be its range.
    Then $E$ does not have the AP, and neither does $A_E$, since $E$ is a complemented subspace of $A_E$.

    By Lemma~\ref{lem forgetting p-matrix levels}, $A_E$ has none of the stated approximation properties. In contrast, $\mathbb C$ has all of them.
\end{proof}

Primitivity and Jacobson semisimplicity fail to be preserved as well, even though the primitive ideal spaces remain homeomorphic.
\begin{example}\label{not-preserve-primitivity-semisimplicity}
    Let $E\neq0$ and let $A_E$ be the algebra constructed in Example~\ref{not-preserve-p-nuclear}. Set
    \[
        I_E=
        \left\{
        \begin{pmatrix}0&e\\0&0\end{pmatrix}:
        e\in E
        \right\}.
    \]
    Then $I_E$ is a non-zero closed two-sided ideal satisfying $I_EA_E=0$. In particular, $A_E$ has no right approximate identity.

    For the Morita equivalence between $A_E$ and $\mathbb C$ constructed above, the definition of coefficient induction gives
    \[
        Ind^{A_E}_{\mathbb C}\left(0\right)=I_E.
    \]
    By Corollary~\ref{cor primitive homeomorphism},
    \[
        \operatorname{Prim}\left(A_E\right)=\{I_E\},
        \qquad
        \operatorname{rad}\left(A_E\right)=I_E.
    \]
    Thus $A_E$ is neither primitive nor Jacobson semisimple, whereas $\mathbb C$ has both properties.

    The primitive ideal spaces are nevertheless homeomorphic, and the radical correspondence of Corollary~\ref{cor radical correspondence} still holds:
    \[
        \operatorname{rad}\left(A_E\right)
        =Ind^{A_E}_{\mathbb C}
        \left(\operatorname{rad}\left(\mathbb C\right)\right).
    \]
    The obstruction to preservation of Jacobson semisimplicity is that coefficient induction does not preserve the zero ideal in this example.
\end{example}

\subsubsection{\texorpdfstring
{Conditions $C_p$, $C'_p$ and $C''_p$}
{Conditions Cp, C'p and C''p}}

We recall Lee's conditions for $p$-operator spaces on $L^p$ spaces~\cite[Section~3]{jung-jin_lee_conditions_2012}.

Let $V$ and $W$ be $p$-operator spaces on $L^p$ spaces. For $\phi\in\left(V\overset{\vee_p}{\otimes}W\right)'$,
$v\in V$ and $w\in W$, define ${}_v\phi\in W'$ and $\phi_w\in V'$ by
\[
    \left({}_v\phi\right)\left(w\right)=\phi_w\left(v\right)=\phi\left(v\otimes w\right).
\]
There are canonical injective maps
\begin{align*}
    \Phi^R_{V,W}:V\otimes W''
    &\longrightarrow
    \left(V\overset{\vee_p}{\otimes}W\right)'',\\
    \Phi^L_{V,W}:V''\otimes W
    &\longrightarrow
    \left(V\overset{\vee_p}{\otimes}W\right)'',
\end{align*}
given by
\begin{align*}
    \Phi^R_{V,W}\left(v\otimes F\right)\left(\phi\right)
    &=F\left({}_v\phi\right),\\
    \Phi^L_{V,W}\left(G\otimes w\right)\left(\phi\right)
    &=G\left(\phi_w\right),
\end{align*}
where $F\in W''$ and $G\in V''$~\cite[Remark~3.4]{jung-jin_lee_conditions_2012}.
Moreover, the natural inclusion of $V\otimes W$ into $\left(V\overset{\vee_p}{\otimes}W\right)''$ has a unique separately weak$^*$-continuous extension
\[
    \Phi_{V,W}:V''\otimes W''
    \longrightarrow
    \left(V\overset{\vee_p}{\otimes}W\right)'',
\]
which is injective~\cite[Corollary~3.9]{jung-jin_lee_conditions_2012}.

\begin{definition}\label{def Cp}
    Let $V$ be a $p$-operator space on an $L^p$ space. We say that $V$ satisfies condition $C'_p$ (respectively, $C''_p$, $C_p$) if the map $\Phi^R_{V,W}$ (respectively, $\Phi^L_{V,W}$, $\Phi_{V,W}$) is isometric with respect
    to the $p$-injective tensor product norm on its domain, for every $p$-operator space $W$ on an $L^p$ space.
\end{definition}

The following result shows that condition $C_{p}$ is equivalent to the conjunction of the other two.
\begin{proposition}\label{prop Cp equivalence}
    Let $V$ be a $p$-operator space on an $L^p$ space.
    Then $V$ satisfies condition $C_p$ if and only if it satisfies both $C'_p$ and $C''_p$.
\end{proposition}

\begin{proof}
    See~\cite[Proposition~3.10]{jung-jin_lee_conditions_2012}.
\end{proof}

\begin{example}\label{example Cp not preserved banach}
    None of the conditions $C_2$, $C'_2$ and $C''_2$ is preserved under Morita equivalence of Banach algebras in the sense of Lafforgue.

    Let $E=C^*\left(\mathbb F_2\right)$, the full group $C^*$-algebra of the free group on two generators, represented faithfully on a Hilbert space. By~\cite{EffrosRuan1990}, $E$ is not locally reflexive, and hence is not exact by Kirchberg's theorem~\cite{Kirchberg1993}. Since condition $C''_2$ is equivalent to local reflexivity and condition $C'_2$ is equivalent to exactness~\cite{jung-jin_lee_conditions_2012,Operator_spaces}, $E$ satisfies neither condition, and therefore does not satisfy condition $C_2$ either.

    Form the algebra $A_E$ of Example~\ref{not-preserve-p-nuclear}. Recall that $A_E$ is Morita equivalent to
    $\mathbb C$ and that there are completely contractive maps
    \[
        j:E\longrightarrow A_E,\qquad
        r:A_E\longrightarrow E
    \]
    with $rj=\operatorname{id}_E$.

    The canonical maps in the definitions of $C_2$, $C'_2$ and $C''_2$ are natural with respect to completely bounded maps. Consequently, each of these conditions is inherited by completely contractive retracts: apply naturality to $j$ and $r$, using $rj=\operatorname{id}_E$ and the complete contractivity of the induced tensor and bidual maps.

    Thus $A_E$ satisfies none of these three conditions, whereas $\mathbb C$ satisfies all of them.
\end{example}

\section{\texorpdfstring{$p$}{p}-strong Morita equivalence for \texorpdfstring{$SQ_{p}$}{SQp} algebras}\label{sec SQP morita}

\subsection{\texorpdfstring{$p$}{p}-strong Morita equivalence}
Let $A$ and $B$ be $SQ_{p}$ algebras. Fix a pair of non-degenerate $p$-operator bimodules $_{A}X_{B}$ and $_{B}Y_{A}$. Assume that there is a completely contractive $A$-balanced bilinear map $\left [ \cdot,\cdot \right ]:Y\times X\longrightarrow B$ such that $\left ( Y,X \right )$ is a $B$-pair and there is a completely contractive $B$-balanced bilinear map $\left ( \cdot,\cdot \right ):X\times Y\longrightarrow A$ such that $\left ( X,Y\right )$ is an $A$-pair.

\begin{definition}\label{def morita context}
    Suppose that the system $\left(A,B,X,Y,\left(\cdot, \cdot\right),[\cdot,\cdot]\right)$ satisfies the above hypotheses. We say that the system is a \emph{$p$-Morita context} for $A$ and $B$ if the following conditions are satisfied:
    \begin{enumerate}
        \item[(A)] $\left (x_{1}, y\right ) x_{2}=x_{1}\left [y, x_{2}\right ], \forall x_{1}, x_{2} \in X, y \in Y $\\
        $\left [ y_{1}, x \right ] y_{2}=y_{1}\left ( x, y_{2}\right ), \forall y_{1}, y_{2} \in Y, x \in X .$
        \item[(G)] The linear map from  $X \overset{h_{p}}{\otimes} Y$  to  $A$  induced by $\left(\cdot,\cdot\right)$ is a complete quotient map.
        \item[(P)] The linear map from  $Y \overset{h_{p}}{\otimes} X$ to $B$ induced by $[\cdot,\cdot]$ is a complete quotient map.
    \end{enumerate}
\end{definition}
The above definition is the analogue, for $SQ_{p}$ algebras, of the classical notion of a Morita context for non-selfadjoint operator algebras, and two $C^{*}$-algebras are strongly Morita equivalent if and only if they are $2$-strongly Morita equivalent as $SQ_{2}$ algebras~\cite[Theorem~6.1 and Theorem~6.2]{blecher_muhly_paulsen_2000}.
\begin{definition}
    Let $A$ and $B$ be $SQ_{p}$ algebras with contractive approximate identities. We say that $A$ and $B$ are \emph{$p$-strongly Morita equivalent} if there is a $p$-Morita context for $A$ and $B$.
\end{definition}

By Theorem~\ref{lemma2.9}, conditions (G) and (P) can equivalently be imposed on the maps induced by the pairings on the balanced Haagerup tensor products.

\begin{proposition}\label{morita context iso}
    Suppose that $A$ and $B$ are $SQ_{p}$ algebras with contractive approximate identity. If $\left(A, B, X, Y, \left(\cdot, \cdot\right), [\cdot, \cdot]\right)$ is a $p$-Morita context, then the map $\left(\, \cdot \,\right)_A$ is a completely isometric isomorphism from $X \overset{h_{p}}{\otimes}_{B} Y$ onto $A$ and $[\, \cdot \, ]_B$ is a completely isometric isomorphism from $Y \overset{h_{p}}{\otimes}_{A} X$ onto $B$.
\end{proposition}

\begin{proof}
    By Theorem~\ref{lemma2.9}, $\widetilde{\Phi}$ is a complete quotient map.
    The compatibility identities and balancing give
    \[
        \begin{aligned}
            \widetilde{\Phi}\left(x\otimes_B y\right)\left(v\otimes_B w\right)
            &=x[y,v]\otimes_B w\\
            &=x\otimes_B[y,v]w\\
            &=\left(x\otimes_B y\right)\left(v,w\right).
        \end{aligned}
    \]
    Hence, by continuity, $\widetilde{\Phi}\left(a\right)b=a\,\widetilde{\Phi}\left(b\right)$ for all $a,b\in X\overset{h_p}{\otimes}_B Y$.
    If $\widetilde{\Phi}\left(a\right)=0$, surjectivity of $\widetilde{\Phi}$ gives $aA=0$, so $a=0$ by non-degeneracy of the right $A$-action and the approximate identity property.
    Thus $\widetilde{\Phi}$ is an injective complete quotient map, and hence a $p$-completely isometric isomorphism.
    The other assertion follows by symmetry.
    Both maps are bimodule isomorphisms by the module identities for the pairings.
\end{proof}

\begin{corollary}\label{cor equivalence relation}
    $p$-strong Morita equivalence is an equivalence relation.
\end{corollary}

\begin{proof}
    Reflexivity is implemented by $\left(A,A,A,A\right)$, with multiplication as both pairings and $e_\alpha^2$ in condition~(3) of Theorem~\ref{lemma2.9}. Symmetry follows by interchanging the algebras and bimodules.

    For transitivity, let $\left(A,B,X_1,Y_1\right)$ and $\left(B,C,X_2,Y_2\right)$ be $p$-Morita contexts, with pairings $\left(\cdot,\cdot\right)_i$ and $[\cdot,\cdot]_i$ ($i=1,2$). Put
    \[
        P=X_1\overset{h_p}{\otimes}_{B}X_2,
        \qquad
        Q=Y_2\overset{h_p}{\otimes}_{B}Y_1,
    \]
    with the induced outer actions. By Theorem~\ref{thm associativity}, Proposition~\ref{morita context iso}, and the coefficient identifications established above, there are natural $p$-completely isometric isomorphisms
    \[
        P\overset{h_p}{\otimes}_{C}Q
        \cong X_1\overset{h_p}{\otimes}_{B}B\overset{h_p}{\otimes}_{B}Y_1
        \cong A,
        \qquad
        Q\overset{h_p}{\otimes}_{A}P\cong C.
    \]
    The resulting pairings are given on elementary tensors by
    \[
        \left(x\otimes_B u,v\otimes_B y\right)
        =\left(x\left(u,v\right)_2,y\right)_1,
        \qquad
        [v\otimes_B y,x\otimes_B u]
        =[v[y,x]_1,u]_2,
    \]
    where $x\in X_1$, $y\in Y_1$, $u\in X_2$ and $v\in Y_2$. They are completely contractive and balanced because they factor through the canonical maps into the balanced tensor products followed by the above isomorphisms. For the compatibility identity (A), it suffices to check on elementary tensors:
    \begin{align*}
        \left(x\otimes_B u,v\otimes_B y\right)\left(x'\otimes_B u'\right)
        &=x\left(u,v\right)_2[y,x']_1\otimes_B u'\\
        &=x\otimes_B \left(u,v\right)_2[y,x']_1u'\\
        &=x\otimes_B u[v[y,x']_1,u']_2\\
        &=\left(x\otimes_B u\right)[v\otimes_B y,x'\otimes_B u'].
    \end{align*}
    The companion identity follows by symmetry, and both extend by continuity. Finally, the unbalanced linearizations of the pairings are the compositions of the canonical quotient maps with the displayed isomorphisms, so they are complete quotient maps. Hence $\left(A,C,P,Q\right)$ is a $p$-Morita context.
\end{proof}

\begin{remark}\label{rem SQP implies banach}
    $p$-strong Morita equivalence of $SQ_{p}$ algebras is stronger than Morita equivalence of the underlying Banach algebras in the sense of Lafforgue. Forgetting the $p$-operator space structures of a Morita context $\left(A,B,X,Y,\left(\cdot,\cdot\right),[\cdot,\cdot]\right)$ leaves Banach modules with contractive pairings, since complete contractivity implies contractivity, so the system is still a Morita equivalence in the sense of Definition~\ref{weak morita}. Hence the invariants of Lafforgue's Morita equivalence are invariants of $p$-strong Morita equivalence as well.
\end{remark}

The simplest instance is given by row and column modules over a matrix algebra.
\begin{example}\label{example row column}
    Let $A$ be an $SQ_p$ algebra with a contractive approximate identity $\left(e_\alpha\right)$, and let $n\in\mathbb N$.
    Put $B=M_n\left(A\right)$, $X=R_n\left(A\right)$ and $Y=C_n\left(A\right)$, with the natural module actions and pairings
    \[
        \left(x,y\right)=xy,\qquad [y,x]=yx.
    \]
    Rectangular matrix multiplication gives complete contractivity of the actions and pairings, while associativity gives
    the balancing and compatibility identities. The actions are non-degenerate by the approximate identities of $A$ and $B$.

    For $1\leq i\leq n$, let $x_{\alpha,i}$ and $y_{\alpha,i}$ be the row and column, respectively, having $e_\alpha$ in
    coordinate $i$ and zeros elsewhere. Then
    \[
        \left(x_{\alpha,1},y_{\alpha,1}\right)
        =e_\alpha^2,\qquad
        \sum_{i=1}^n[y_{\alpha,i},x_{\alpha,i}]
        =\operatorname{diag}\left(e_\alpha^2,
        \cdots,e_\alpha^2\right).
    \]
    These form contractive approximate identities for $A$ and $B$, respectively.
    The factors of $e_\alpha^2$ are contractive, and the row $\left(y_{\alpha,1},\cdots,y_{\alpha,n}\right)$ and column $\left(x_{\alpha,1},\cdots,x_{\alpha,n}\right)^t$ both identify with $\operatorname{diag}\left(e_\alpha,\cdots,e_\alpha\right)$, so they are contractive as well.
    Theorem~\ref{lemma2.9} therefore shows that $A$ and $M_n\left(A\right)$ are $p$-strongly Morita equivalent.
\end{example}

A similar construction gives an equivalence with the stabilization of an algebra.

\begin{proposition}
    Let $A$ and $B$ be $L^p$-operator algebras with contractive approximate identities, and let $\left(A,B,X,Y,\left(\cdot,\cdot\right),[\cdot,\cdot]\right)$ be a $p$-Morita context. Put
    \[
        B_\infty=B\overset{\vee_p}{\otimes}K\left(\ell^p\right).
    \]
    Then $A$ and $B_\infty$ are $p$-strongly Morita equivalent.

    More precisely, let $R_\infty\left(X\right)$ and $C_\infty\left(Y\right)$ be the completions of the increasing unions of $R_n\left(X\right)$ and $C_n\left(Y\right)$, respectively, under the inclusions given by padding with zeros.
    The resulting equivalence is implemented by $R_\infty\left(X\right)$ and $C_\infty\left(Y\right)$, with pairings given on finite rows and columns by
    \[
        \begin{aligned}
            \left(\left(x_1,\cdots,x_n\right),\left(y_1,\cdots,y_n\right)^t\right)_\infty
            &=\sum_{i=1}^n\left(x_i,y_i\right),\\
            [\left(y_1,\cdots,y_n\right)^t,\left(x_1,\cdots,x_m\right)]_\infty
            &=\left([y_i,x_j]\right)_{\substack{1\le i\le n\\1\le j\le m}}.
        \end{aligned}
    \]
\end{proposition}

\begin{proof}
    By the spatial realization of the $p$-injective tensor product, $B_\infty$ is the completion of the increasing union of the finite matrix corners $M_n\left(B\right)$, with their inherited matrix norms.
    On finite rows, columns and matrices, the natural module actions and the displayed pairings are given by matrix
    multiplication using the original actions and pairings.
    Rectangular complete contractivity gives their continuous $p$-completely contractive extensions, and the balancing, bimodule and compatibility identities follow from those of the original context.

    Choose contractive approximate identities $\left(e_\alpha\right)$ and $\left(f_\beta\right)$ of $A$ and $B$ with the contractive factorizations of Theorem~\ref{lemma2.9}. Then
    \[
        d_{\beta,n}
        =\operatorname{diag}\left(f_\beta,\cdots,f_\beta\right)
        \in M_n\left(B\right)
    \]
    is a contractive approximate identity for $B_\infty$, indexed by $\left(\beta,n\right)$ with the product order.
    Indeed, convergence on finite matrix corners extends by density and uniform contractivity.
    The same argument on finite rows and columns, using non-degeneracy of the original actions, proves non-degeneracy of the extended actions.

    Embedding $X$ and $Y$ in the first coordinates of $R_\infty\left(X\right)$ and $C_\infty\left(Y\right)$ transfers the contractive factorization of each $e_\alpha$ to the new context.
    For a factorization $f_\beta=\sum_{i=1}^{k_\beta}[v_i,u_i]$ with contractive row $\left(v_1,\cdots,v_{k_\beta}\right)$ and column $\left(u_1,\cdots,u_{k_\beta}\right)^t$, let $V$ and $U$ be the rectangular block-diagonal enlargements of $\left(v_1,\cdots,v_{k_\beta}\right)$ and $\left(u_1,\cdots,u_{k_\beta}\right)^t$ consisting of $n$ copies of the original row and column, respectively. Then
    \[
        d_{\beta,n}=[V,U]_\infty.
    \]
    Thus $\left\|V\right\|=\left\|\left(v_1,\cdots,v_{k_\beta}\right)\right\|\le1$ and $\left\|U\right\|=\left\|\left(u_1,\cdots,u_{k_\beta}\right)^t\right\|\le1$. By Theorem~\ref{lemma2.9}, both pairings induce complete quotient maps, giving the asserted $p$-Morita context.
\end{proof}

Applying the proposition to the self-equivalence context of an approximately unital $L^p$-operator algebra $A$ shows that $A$ is $p$-strongly Morita equivalent to $A\overset{\vee_p}{\otimes}K\left(\ell^p\right)$.
By symmetry and transitivity, two $L^p$-operator algebras with contractive approximate identities are $p$-strongly
Morita equivalent if and only if their stabilizations are $p$-strongly Morita equivalent.

\begin{example}\label{K(lp) and C}
    Let $\left(\Omega,\mu\right)$ be a measure space with $E=L^p\left(\mu\right)\neq\{0\}$. Then $K\left(E\right)$ and $\mathbb C$ are $p$-strongly Morita equivalent.

    Since $E$ is reflexive and has the metric approximation property, $K\left(E\right)$ has a contractive approximate identity. Indeed, by taking convex combinations of finite-rank contractions converging strongly to $1_E$, one obtains a net $\left(P_\alpha\right)$ converging strongly to $1_E$ whose adjoints converge strongly to $1_{E'}$. Compactness then gives
    $P_\alpha T\to T$ and $TP_\alpha\to T$ in norm for every $T\in K\left(E\right)$.

    Put $A=K\left(E\right)$, $B=\mathbb C$, $X=E^c$ and $Y=\left(E'\right)^r$, with the natural module actions and pairings
    \[
        \left(x,f\right)=x\otimes f,\qquad [f,x]=f\left(x\right),
    \]
    where $x\otimes f$ denotes the rank-one operator $\xi\mapsto f\left(\xi\right)x$.
    The actions and pairings are $p$-completely contractive, and the balancing, bimodule and compatibility identities follow from operator composition. The module actions are non-degenerate by considering rank-one operators.

    By~\cite[Theorem~3.5]{ALR}, the linearization
    \[
        E^c\overset{h_p}{\otimes}\left(E'\right)^r
        \longrightarrow K\left(E\right)
    \]
    of the first pairing is a $p$-completely isometric isomorphism.
    For the second pairing, choose norm-one $x_0\in E$ and $f_0\in E'$ with $f_0\left(x_0\right)=1$. Since $[f_0,x_0]=1$, Theorem~\ref{lemma2.9} gives the complete quotient property of its linearization.
    Thus the two pairings give a $p$-Morita context.
\end{example}

Morita equivalence also determines the center of an algebra.
\begin{theorem}\label{thm center p}
    If $A$ and $B$ are unital $SQ_{p}$ algebras that are $p$-strongly Morita equivalent, then their centers are $p$-completely isometrically isomorphic.
\end{theorem}
\begin{proof}
    Let $\left(A,B,X,Y,\left(\cdot,\cdot\right),[\cdot,\cdot]\right)$ be a $p$-Morita context.
    By Remark~\ref{rem SQP implies banach} and Theorem~\ref{center}, there is a bounded algebra isomorphism
    $\theta:Z\left(A\right)\longrightarrow Z\left(B\right)$ characterized by
    \[
        ax=x\theta\left(a\right)
        \qquad\left(a\in Z\left(A\right),\ x\in X\right).
    \]

    Fix $\varepsilon>0$. Applying Corollary~\ref{cor unital criterion} to the pairing $[\cdot,\cdot]:Y\times X\longrightarrow B$ yields $y_1,\cdots,y_n\in Y$ and $x_1,\cdots,x_n\in X$ such that
    \[
        1_B=\sum_{i=1}^n[y_i,x_i],
        \qquad
        \left\|\left(y_1,\cdots,y_n\right)\right\|\,\left\|\left(x_1,\cdots,x_n\right)^t\right\|<1+\varepsilon.
    \]
    For $a\in Z\left(A\right)$, define
    \[
        \theta_\varepsilon\left(a\right)=\sum_{i=1}^n[y_i,ax_i].
    \]
    As in the proof of Theorem~\ref{center}, the relation $x\theta_\varepsilon\left(a\right)=ax$ holds for all $x\in X$, and faithfulness of the right $B$-action on $X$ then gives $\theta_\varepsilon\left(a\right)=\theta\left(a\right)$. Hence $\theta\left(a\right)=\sum_i[y_i,ax_i]$ is independent of the choice of decomposition of $1_B$.

    To estimate the complete norm, let $a\in M_k\left(Z\left(A\right)\right)$. Writing $R^{\left(k\right)}$ and $C^{\left(k\right)}$ for the block-diagonal amplifications of $R=\left(y_1,\cdots,y_n\right)$ and $C=\left(x_1,\cdots,x_n\right)^t$, we have
    $\left\|R^{\left(k\right)}\right\|=\left\|R\right\|$ and $\left\|C^{\left(k\right)}\right\|=\left\|C\right\|$. The rectangular pairing estimate therefore gives
    \[
        \left\|\left(\theta\right)_k\left(a\right)\right\|
        \leq
        \left\|R^{\left(k\right)}\right\|\left\|a\right\|
        \left\|C^{\left(k\right)}\right\|
        =\left\|R\right\|\left\|C\right\|\left\|a\right\|
        <\left(1+\varepsilon\right)\left\|a\right\|.
    \]
    Since $\varepsilon$ is arbitrary, it follows that $\theta$ is $p$-completely contractive. The same argument, with $A$ and $B$ and the two pairings interchanged, applies to $\theta^{-1}$, proving the assertion.
\end{proof}

\begin{corollary}\label{cor commutative isomorphism}
    Let $A$ and $B$ be commutative unital $SQ_p$ algebras with norm-one identities.
    Then $A$ and $B$ are $p$-strongly Morita equivalent if and only if they are $p$-completely isometrically isomorphic.
\end{corollary}
\begin{proof}
    The forward implication follows from Theorem~\ref{thm center p}.
    For the converse, transport the self-equivalence context of $A$ along the given $p$-completely isometric algebra isomorphism.
\end{proof}

The following example distinguishes the two notions of Morita equivalence.

\begin{example}\label{rem not morita equivalent}
    The converse of Remark~\ref{rem SQP implies banach} fails for every $1<p<\infty$.

    In $M_2=B\left(\ell^p_2\right)$, put
    \[
        e=\begin{pmatrix}1&1\\0&0\end{pmatrix},
        \qquad
        f=\begin{pmatrix}1&0\\0&0\end{pmatrix},
    \]
    and consider the unital $L^p$-operator algebras
    \[
        A=\mathbb Ce+\mathbb CI_2,
        \qquad
        B=\mathbb Cf+\mathbb CI_2.
    \]
    Both are algebraically isomorphic to $\mathbb C^2$, hence boundedly isomorphic and Morita equivalent as Banach algebras by Example~\ref{rem isomorphic morita}.

    However, $\left\|e\right\|=2^{1/q}>1$, where $q$ is the conjugate exponent of $p$, whereas every idempotent in $B$ has norm at most one. Thus $A$ and $B$ are not isometrically isomorphic. By Corollary~\ref{cor commutative isomorphism}, they cannot be $p$-strongly Morita equivalent.
\end{example}

\subsection{Approximation properties}\label{sec approximation properties}
We establish the invariance of the approximation properties introduced in Subsection~\ref{sec approximate without invariance}, including Lee's conditions.

\subsubsection{Approximation properties and their Morita invariance}\label{sec ap morita invariance}

Let $A$ and $B$ be $SQ_p$ algebras with contractive approximate identities, and fix a $p$-Morita context
$\left(A,B,X,Y,\left(\cdot,\cdot\right),[\cdot,\cdot]\right)$. By Theorem~\ref{lemma2.9}, choose a contractive approximate identity
\[
    e_\alpha=\sum_{i=1}^{n_\alpha}
    \left(x_i^\alpha,y_i^\alpha\right)
\]
for $A$, where the row $R_\alpha=\left(x_1^\alpha,\cdots,x_{n_\alpha}^\alpha\right)$ and the column $C_\alpha=\left(y_1^\alpha,\cdots,y_{n_\alpha}^\alpha\right)^t$ are contractive.

Fix $\alpha$ and define maps
\begin{align*}
    f_\alpha^X &: X \longrightarrow C_{n_\alpha}\left(B\right), && x \longmapsto \left([y_1^\alpha,x],\cdots,[y_{n_\alpha}^\alpha,x]\right)^t,\\
    f_\alpha^Y &: Y \longrightarrow R_{n_\alpha}\left(B\right), && y \longmapsto \left([y,x_1^\alpha],\cdots,[y,x_{n_\alpha}^\alpha]\right),\\
    g_\alpha^X &: C_{n_\alpha}\left(B\right) \longrightarrow X, && \left(b_1,\cdots,b_{n_\alpha}\right)^t \longmapsto \sum_{i=1}^{n_\alpha} x_i^\alpha b_i,\\
    g_\alpha^Y &: R_{n_\alpha}\left(B\right) \longrightarrow Y, && \left(b_1,\cdots,b_{n_\alpha}\right) \longmapsto \sum_{i=1}^{n_\alpha} b_i y_i^\alpha.
\end{align*}
The rectangular amplification estimates, applied to block-diagonal copies of $R_\alpha$ and $C_\alpha$, show that all
four maps are $p$-completely contractive. The first two are right $B$-module maps, and the last two are left $B$-module maps. The compatibility identities give
\[
    g_\alpha^Xf_\alpha^X\left(x\right)=e_\alpha x,\qquad
    g_\alpha^Yf_\alpha^Y\left(y\right)=ye_\alpha.
\]
There are analogous factorizations with $A$ and $B$, and $X$ and $Y$, interchanged.

The same factorizations of the approximate identity give approximating maps between the algebras themselves.
\begin{corollary}\label{approximate map}
    Let $A$ and $B$ be two $SQ_{p}$ algebras, with contractive approximate identities, which are $p$-strongly Morita equivalent. There are two nets of $p$-completely contractive maps $\varphi_{\alpha}:A\longrightarrow M_{n_{\alpha}}\left(B\right)$ and $\psi_{\alpha}:M_{n_{\alpha}}\left(B\right)\longrightarrow A$ such that $\left(\psi_\alpha\circ\varphi_{\alpha}\right)\left(a\right)=e_{\alpha}ae_{\alpha}$ for every $a\in A$, where $\left \{ n_{\alpha} \right \}$ is a net of positive integers and $\left(e_{\alpha}\right)_{\alpha}$ is a contractive approximate identity of $A$.
\end{corollary}
\begin{proof}
    We identify $A$ with $X\overset{h_p}{\otimes}_B Y$ by Proposition~\ref{morita context iso}, and $M_{n_\alpha}\left(B\right)$ with $C_{n_\alpha}\left(B\right)\overset{h_p}{\otimes}_B R_{n_\alpha}\left(B\right)$ by Proposition~\ref{prop amplification}, and set
    \[
        \varphi_\alpha=f_\alpha^X\otimes_B f_\alpha^Y,
        \qquad
        \psi_\alpha=g_\alpha^X\otimes_B g_\alpha^Y.
    \]
    By functoriality of the module Haagerup tensor product, $\varphi_\alpha$ and $\psi_\alpha$ are $p$-completely contractive. Then $\left(\psi_\alpha\circ\varphi_\alpha\right)\left(a\right)=e_\alpha ae_\alpha$ for every $a\in A$ by the preceding identities.
\end{proof}

The following permanence result is similar to~\cite[Lemma~2.1]{forough_hilbert_2017}.
\begin{theorem}\label{morita invariant approximation}
    Let $A$ and $B$ be $p$-strongly Morita equivalent $SQ_{p}$ algebras with contractive approximate identities. Then $A$ has $p$-nuclearity, $p$-CCAP, $p$-CBAP, $p$-OAP or strong $p$-OAP if and only if $B$ has the same property. Moreover, the optimal $p$-CBAP constants of $A$ and $B$ coincide.
\end{theorem}
\begin{proof}
    By symmetry, it suffices to show that each of the properties passes from $B$ to $A$. Choose the $p$-completely contractive maps $\varphi_\alpha:A\longrightarrow M_{n_\alpha}\left(B\right)$ and $\psi_\alpha:M_{n_\alpha}\left(B\right)\longrightarrow A$ of Corollary~\ref{approximate map}, so that $\psi_\alpha\varphi_\alpha\left(a\right)=e_\alpha ae_\alpha\to a$ for every $a\in A$.

    Let $D$ be a $p$-operator space and suppose that $\left(T_\mu\right)$ is a net of finite-rank $p$-completely bounded maps on $B$ such that
    \[
        \left(\operatorname{id}_D\otimes T_\mu\right)\left(z\right)\to z
        \qquad
        \left(z\in D\overset{\vee_p}{\otimes}B\right).
    \]
    Define the finite-rank maps
    \[
        \Phi_{\alpha,\mu}
        =\psi_\alpha\circ\left(T_\mu\right)_{n_\alpha}
        \circ\varphi_\alpha:A\longrightarrow A.
    \]
    They satisfy $\left\|\Phi_{\alpha,\mu}\right\|_{pcb}\leq\left\|T_\mu\right\|_{pcb}$. By Lemma~\ref{lemma matrix tensor bidual}(1),
    \[
        D\overset{\vee_p}{\otimes}M_n\left(B\right)
        \cong M_n\left(D\overset{\vee_p}{\otimes}B\right),
    \]
    and under this identification the map $\operatorname{id}_D\otimes\left(T_\mu\right)_n$ acts entrywise as $\operatorname{id}_D\otimes T_\mu$. For each fixed $n$, these maps therefore converge in the point-norm topology to the identity. Functoriality of the injective tensor product now gives, for fixed $\alpha$ and every $u\in D\overset{\vee_p}{\otimes}A$,
    \[
        \lim_\mu\left(\operatorname{id}_D\otimes
        \Phi_{\alpha,\mu}\right)\left(u\right)
        =\left(\operatorname{id}_D\otimes
        \left(\psi_\alpha\varphi_\alpha\right)\right)\left(u\right).
    \]
    The maps on the right are contractions and converge to the identity on the algebraic tensor product $D\otimes A$, since $\psi_\alpha\varphi_\alpha\left(a\right)\to a$ for every $a\in A$. By density and uniform contractivity, they converge
    pointwise in norm on $D\overset{\vee_p}{\otimes}A$. Given a finite subset of $D\overset{\vee_p}{\otimes}A$
    and a positive tolerance, first choosing $\alpha$ and then $\mu$ in these two limits gives simultaneous approximation on that set.
    Thus, by the usual reindexing argument (cf.~\cite[Lemma~2.1]{blecher_generalization_1996}), there is a net $\left(S_\gamma\right)$ selected from $\{\Phi_{\alpha,\mu}\}$ such that
    \[
        \left(\operatorname{id}_D\otimes S_\gamma\right)\left(u\right)
        \longrightarrow u
        \qquad
        \left(u\in D\overset{\vee_p}{\otimes}A\right).
    \]

    For the $p$-OAP and the strong $p$-OAP, take $D=K\left(\ell^p\right)$ and $D=B\left(\ell^p\right)$, respectively.
    For the $p$-CBAP and the $p$-CCAP, take $D=\mathbb C$, using the canonical identification $\mathbb C\overset{\vee_p}{\otimes}B=B$. If $\left\|T_\mu\right\|_{pcb}\leq K$ for every $\mu$, then $\left\|S_\gamma\right\|_{pcb}\leq K$ for every $\gamma$. This proves preservation of the $p$-CBAP and of the $p$-CCAP, and by symmetry the optimal $p$-CBAP constants coincide.

    Finally, if $B$ is $p$-nuclear, take $D=\mathbb C$ and $T_\mu=\eta_\mu\theta_\mu$, where $\theta_\mu:B\longrightarrow M_{m_\mu}$ and $\eta_\mu:M_{m_\mu}\longrightarrow B$ are the $p$-completely contractive factorization maps.
    Each $\Phi_{\alpha,\mu}$ then factors through $M_{n_\alpha m_\mu}$ via the $p$-completely contractive maps
    \[
        \left(\theta_\mu\right)_{n_\alpha}\varphi_\alpha,
        \qquad \psi_\alpha\left(\eta_\mu\right)_{n_\alpha},
    \]
    using $M_{n_\alpha}\left(M_{m_\mu}\right)=M_{n_\alpha m_\mu}$. The selected net $\left(S_\gamma\right)$ therefore witnesses $p$-nuclearity of $A$.
\end{proof}

\subsubsection{Conditions \texorpdfstring{$C_{p}$, $C'_{p}$ and $C''_{p}$}{Cp, C'p and C''p} for $p$-operator spaces}

We establish the permanence of the conditions in Definition~\ref{def Cp} under suitable completely contractive factorizations. For each of these conditions, scalar isometry for every $p$-operator space $W$ on an $L^p$ space is equivalent to $p$-complete isometry. Indeed, one may apply the scalar condition with $M_n\left(W\right)$ in place of $W$ and use the canonical identifications in Lemma~\ref{lemma matrix tensor bidual}, which commute with the defining maps on algebraic tensors. See also~\cite[p.~1085]{zhao_dong_p_mapping_2014}. We shall use these equivalent formulations interchangeably.

\begin{theorem}\label{thm Lee permanence}
    Let $A$ and $B_i$, $i\in I$, be $p$-operator spaces on $L^p$ spaces, where $I$ is a directed set. Suppose that there are $p$-completely contractive maps
    \[
        \varphi_i:A\longrightarrow B_i,
        \qquad
        \psi_i:B_i\longrightarrow A,
    \]
    and put $S_i=\psi_i\varphi_i$.

    \begin{enumerate}
        \item[(1)] If $S_i\left(a\right)\xrightarrow{} a$ in norm for every $a\in A$ and every $B_i$ satisfies $C'_p$, then $A$ satisfies $C'_p$.

        \item[(2)] If $S_i''\left(F\right)\xrightarrow{w^{*}}F$ for every $F\in A''$ and every $B_i$ satisfies $C''_p$, then $A$ satisfies $C''_p$.
    \end{enumerate}
\end{theorem}

\begin{proof}
    Fix a $p$-operator space $W$ on an $L^p$ space. By the contractive maps and commutative diagrams in~\cite[Lemma~3.1 and Remark~3.4]{jung-jin_lee_conditions_2012}, we have
    \[
        \left\|u\right\|_{\vee_p}
        \leq\left\|\Phi^R_{A,W}\left(u\right)\right\|
        \qquad\left(u\in A\otimes W''\right)
    \]
    and
    \[
        \left\|v\right\|_{\vee_p}
        \leq\left\|\Phi^L_{A,W}\left(v\right)\right\|
        \qquad\left(v\in A''\otimes W\right).
    \]
    For the latter inequality, we also use the symmetry of the $p$-injective tensor product for spaces on $L^p$ spaces.

    The defining slice formulas give
    \[
        \Phi^R_{A,W}\left(\left(S_i\otimes\operatorname{id}\right)\left(u\right)\right)
        =
        \left(\psi_i\otimes\operatorname{id}_W\right)''
        \Phi^R_{B_i,W}
        \left(\left(\varphi_i\otimes\operatorname{id}\right)\left(u\right)\right),
    \]
    and
    \[
        \Phi^L_{A,W}\left(\left(S_i''\otimes\operatorname{id}\right)\left(v\right)\right)\\
        =
        \left(\psi_i\otimes\operatorname{id}_W\right)''
        \Phi^L_{B_i,W}
        \left(\left(\varphi_i''\otimes\operatorname{id}\right)\left(v\right)\right).
    \]

    For (1), functoriality and condition $C'_p$ for $B_i$ give
    \[
        \left\|\Phi^R_{A,W}
        \left(\left(S_i\otimes\operatorname{id}\right)\left(u\right)\right)\right\|
        \leq\left\|u\right\|_{\vee_p}.
    \]
    Since
    \[
        \left\|\Phi^R_{A,W}\left(a\otimes F\right)\right\|
        \leq\left\|a\right\|\left\|F\right\|,
    \]
    and $S_i\left(a\right)\to a$ in norm for every $a\in A$, the left-hand expressions inside the norm converge in norm to $\Phi^R_{A,W}\left(u\right)$. Thus $\left\|\Phi^R_{A,W}\left(u\right)\right\|\leq\left\|u\right\|_{\vee_p}$.

    For (2), functoriality and condition $C''_p$ for $B_i$ similarly give
    \[
        \left\|\Phi^L_{A,W}
        \left(\left(S_i''\otimes\operatorname{id}\right)\left(v\right)\right)\right\|
        \leq\left\|v\right\|_{\vee_p}.
    \]
    By the slice formula and the hypothesis on $S_i''$, the expressions inside the norm converge weak$^*$ to $\Phi^L_{A,W}\left(v\right)$. Weak$^*$ lower semicontinuity of the norm therefore gives $\left\|\Phi^L_{A,W}\left(v\right)\right\|\leq\left\|v\right\|_{\vee_p}$.

    Together with the reverse inequalities established above, this proves both assertions.
\end{proof}

We also need the stability of these conditions under finite matrix amplification.

\begin{lemma}\label{lemma matrix Cp}
    Let $X$ be a $p$-operator space on an $L^p$ space.
    If $X$ satisfies condition $C'_p$ (respectively, $C''_p$), then so does $M_n\left(X\right)$ for every $n\in\mathbb N$.
\end{lemma}

\begin{proof}
    Fix a $p$-operator space $W$ on an $L^p$ space.
    By parts (2) and (3) of Lemma~\ref{lemma matrix tensor bidual}, the following diagram commutes, the vertical arrows being $p$-completely isometric isomorphisms:
    $$\begin{tikzcd}
            M_{n}\left(X\right)\overset{\vee_{p}}{\otimes}W'' \arrow[rr, "\Phi^{R}_{M_{n}\left(X\right),W}  "] \arrow[d, "\cong"] & & \left(M_{n}\left(X\right)\overset{\vee_{p}}{\otimes}W\right)'' \arrow[d, "\cong"] \\
            M_{n}\left(X\overset{\vee_{p}}{\otimes}W''\right) \arrow[rr, "\left(\Phi^{R}_{X,W}\right)_{n}"] & & M_{n}\left(\left(X\overset{\vee_{p}}{\otimes}W\right)''\right)
    \end{tikzcd}$$
    Commutativity is checked on algebraic tensors by applying the defining slice formulas entrywise.
    If $X$ has property $C'_p$, then $\Phi^R_{X,W}$ is $p$-completely isometric, and hence $\left(\Phi^R_{X,W}\right)_n$ is $p$-completely isometric. Therefore, $\Phi^R_{M_n\left(X\right),W}$ is $p$-completely isometric, and $M_n\left(X\right)$ has property $C'_p$.

    The case of property $C''_p$ is analogous, with $\Phi^L$ in place of $\Phi^R$ and $\left(M_n\left(X\right)\right)''\overset{\vee_p}{\otimes}W\cong M_n\left(X''\overset{\vee_p}{\otimes}W\right)$ in place of the first vertical isomorphism. Since $W$ was arbitrary, this proves both assertions.
\end{proof}

As an application, these conditions are invariant under Morita equivalence.
\begin{corollary}\label{cor cp'}
    If $A$ and $B$ are $L^{p}$-operator algebras with contractive approximate identities that are $p$-strongly Morita equivalent, then $A$ has property $C'_{p}$ if and only if $B$ has property $C'_{p}$.
\end{corollary}
\begin{proof}
    Suppose that $B$ satisfies condition $C'_p$.
    By Lemma~\ref{lemma matrix Cp}, so does each $M_n\left(B\right)$. Corollary~\ref{approximate map} provides the factorizations required in Theorem~\ref{thm Lee permanence}(1), so $A$ satisfies $C'_p$.
    The converse follows by symmetry.
\end{proof}


The following lemma supplies the bidual convergence required in Theorem~\ref{thm Lee permanence}(2) for the approximation maps of Corollary~\ref{approximate map}.

\begin{lemma}\label{arens}
    Let $A$ be an Arens regular Banach algebra with a contractive approximate identity $\left(e_\alpha\right)$. For $S_\alpha\left(a\right)=e_\alpha ae_\alpha$, we have $S_\alpha''\left(F\right)\longrightarrow F$ in the weak$^*$ topology for every $F\in A''$.
\end{lemma}

\begin{proof}
    By Arens regularity, $A''$ carries the separately weak$^*$-continuous Arens product, and the bounded net $\left(e_\alpha\right)$ converges weak$^*$ to its identity $E$.

    For $a,b\in A$ and $f\in A'$, write $a\cdot f\cdot b\in A'$ for the Arens extension
    \[
        \left(a\cdot f\cdot b\right)\left(x\right)=f\left(axb\right)
        \qquad\left(x\in A\right).
    \]
    The linear span of such functionals is norm dense in $A'$. Indeed, if $F\in A''$ annihilates all of them, then
    \[
        \langle aFb,f\rangle
        =\langle F,a\cdot f\cdot b\rangle
        =0
    \]
    for every $a,b\in A$ and $f\in A'$, so $aFb=0$. Letting first $a=e_\alpha$ and then $b=e_\beta$, and using that $E$ is the identity of $A''$, gives $Fb=0$ for every $b\in A$ and then $F=FE=0$. The density therefore follows from the Hahn--Banach theorem.

    For $a\cdot f\cdot b$ we have
    \[
        S_\alpha'\left(a\cdot f\cdot b\right)\left(x\right)
        =\left(a\cdot f\cdot b\right)\left(e_\alpha x e_\alpha\right)
        =f\left(ae_\alpha x e_\alpha b\right),
    \]
    and hence
    \[
        \begin{aligned}
            \left\|S_\alpha'\left(a\cdot f\cdot b\right)-a\cdot f\cdot b\right\|
            &\leq \left\|f\right\|\bigl(
            \left\|ae_\alpha-a\right\|\left\|b\right\|
            +\left\|a\right\|\left\|e_\alpha b-b\right\|
            \bigr)\longrightarrow 0.
        \end{aligned}
    \]
    By linearity, density and $\left\|S_\alpha'\right\|\leq1$, this norm convergence holds for every $f\in A'$. Finally,
    \[
        \langle S_\alpha''\left(F\right)-F,f\rangle
        =\langle F,S_\alpha'\left(f\right)-f\rangle
        \longrightarrow 0
    \]
    for every $F\in A''$ and $f\in A'$, proving the asserted weak$^*$ convergence.
\end{proof}

For $1<p<\infty$, every concrete $SQ_p$-operator
algebra is Arens regular: $SQ_p$ spaces are
super-reflexive, and Arens regularity passes to
closed subalgebras of $B\left(E\right)$ for a super-reflexive
Banach space $E$
\cite[Theorem~1 and Corollary~1]{daws_arens_2004}.
In particular, Lemma~\ref{arens} applies to
$L^p$-operator algebras with contractive
approximate identities.

\begin{corollary}\label{cor Cp double prime inv}
    For $1<p<\infty$, if $A$ and $B$ are $L^{p}$-operator algebras with contractive approximate identities that are $p$-strongly Morita equivalent, then $A$ has property $C''_{p}$ if and only if $B$ has property $C''_{p}$.
\end{corollary}

\begin{proof}
    Suppose that $B$ satisfies condition $C''_p$.
    By Lemma~\ref{lemma matrix Cp}, so does each $M_n\left(B\right)$.
    The approximation maps of Corollary~\ref{approximate map} satisfy
    \[
        \left(\psi_\alpha\varphi_\alpha\right)''\left(F\right)
        \xrightarrow{w^*}F
        \qquad\left(F\in A''\right)
    \]
    by Lemma~\ref{arens}. Theorem~\ref{thm Lee permanence}(2) therefore shows that $A$ satisfies $C''_p$.
    The converse follows by symmetry.
\end{proof}

Finally, combining the invariance of the two conditions with Proposition~\ref{prop Cp equivalence} gives the corresponding invariance of property $C_{p}$.
\begin{corollary}\label{cor Cp inv}
    For $1<p<\infty$, if $A$ and $B$ are $L^{p}$-operator algebras with contractive approximate identities that are $p$-strongly Morita equivalent, then $A$ has property $C_{p}$ if and only if $B$ has property $C_{p}$.
\end{corollary}
\begin{proof}
    By Proposition~\ref{prop Cp equivalence}, $A$ has property $C_{p}$ if and only if it has both $C'_{p}$ and $C''_{p}$, and the same holds for $B$. The claim therefore follows from Corollary~\ref{cor cp'} and Corollary~\ref{cor Cp double prime inv}.
\end{proof}

\section{Examples of \texorpdfstring
{$p$}{p}-strong Morita equivalence}
\label{sec examples}

In this section we establish $p$-strong Morita equivalences for two classes of examples: the full and reduced $L^p$-operator algebras of equivalent \'etale groupoids, and the $\ell^p$ uniform Roe algebra and $\ell^p$ uniform algebra of a metric space of bounded geometry.
Throughout, $1<p<\infty$ and $q$ is the conjugate exponent of $p$.

\subsection{\texorpdfstring{Groupoid $L^p$-operator algebras}{Groupoid Lp-operator algebras}}\label{sec groupoid algebras}
Let $G$ and $H$ be locally compact, locally Hausdorff, \'etale groupoids with locally compact Hausdorff unit spaces $G^{\left(0\right)}$ and $H^{\left(0\right)}$. Let $Z$ be a locally compact, locally Hausdorff $\left(G,H\right)$-equivalence, that is, $G$ acts freely and properly on $Z$ on the left with a continuous, open map $r_{Z}:Z\longrightarrow G^{\left(0\right)}$ and $H$ acts freely and properly on the right with a continuous, open map $s_{Z}:Z\longrightarrow H^{\left(0\right)}$, the actions commute, and $r_{Z}$, $s_{Z}$ induce homeomorphisms
$$
    Z/H\cong G^{\left(0\right)},\qquad G\backslash Z\cong H^{\left(0\right)}.
$$
Thus each $r_{Z}$-fibre is a single $H$-orbit and each $s_{Z}$-fibre is a single $G$-orbit. Write $G_{u}=s^{-1}\left(u\right)$ and $H_{v}=s^{-1}\left(v\right)$ for the $s$-fibres, and let $Z^{op}=\{\bar z:z\in Z\}$ be the opposite space, with range and source interchanged. Since the groupoids are \'etale, all these fibres are discrete, and $\ell^{p}$ refers to the counting measure. The linking groupoid of the equivalence is
$$
    L=G\sqcup Z\sqcup Z^{op}\sqcup H,
$$
with $L^{\left(0\right)}=G^{\left(0\right)}\sqcup H^{\left(0\right)}$.
The linking groupoid is again locally compact, locally Hausdorff and \'etale; see~\cite[Section~3]{chung2026moritaequivalenceetale}.
For a locally compact, locally Hausdorff space $K$, we write
$$
    \mathcal{C}\left(K\right)=\operatorname{span}\left\{f\in C_{c}\left(U\right):U\subset K\ \text{open Hausdorff}\right\}.
$$
When $K$ is Hausdorff, $\mathcal{C}\left(K\right)=C_{c}\left(K\right)$.
When $K$ is an \'etale groupoid with Hausdorff unit space, we write $\mathrm{Bis}\left(K\right)$ for the inverse semigroup of open bisections of $K$. Every open bisection is Hausdorff, and
\[
    \mathcal C\left(K\right)
    =
    \operatorname{span}
    \{C_c\left(V\right):V\in\mathrm{Bis}\left(K\right)\},
\]
where the functions in $C_c\left(V\right)$ are extended by zero outside $V$; see~\cite[Section~4.1]{bisection}.
We use this convention also for functions on the components of the linking groupoid.
Moreover, $\mathcal{C}\left(L\right)$ is described by block matrices
$$
    \mathcal{C}\left(L\right)=\begin{pmatrix}\mathcal{C}\left(G\right)&\mathcal{C}\left(Z\right)\\ \mathcal{C}\left(Z^{op}\right)&\mathcal{C}\left(H\right)\end{pmatrix},
$$
the product being the usual block multiplication.

Let $K$ be a locally compact, locally Hausdorff, \'etale groupoid with Hausdorff unit space, and let $1<p<\infty$.
For $u\in K^{\left(0\right)}$, write $K_u=s^{-1}\left(u\right)$ and $K^u=r^{-1}\left(u\right)$.
For a set $S$, write $\ell_n^p\left(S\right)$ for $\ell_n^p\left(\ell^p\left(S\right)\right)$.
We begin with the reduced norm. For $u\in K^{\left(0\right)}$, the regular representation $\operatorname{Ind}\delta_{u}$ acts on $\ell^{p}\left(K_{u}\right)$ by
$$
    \left(\operatorname{Ind}\delta_{u}\right)\left(f\right)\xi\left(\gamma\right)=\sum\limits_{r\left(\eta\right)=r\left(\gamma\right)}f\left(\eta\right)\,\xi\left(\eta^{-1}\gamma\right),
$$
for $\xi\in \ell^{p}\left(K_{u}\right)$ and $\gamma\in K_{u}$, and the \emph{reduced norm} of $f\in \mathcal{C}\left(K\right)$ is
$$
    \left\|f\right\|_{p,red}=\sup_{u\in K^{\left(0\right)}}\left\|\left(\operatorname{Ind}\delta_{u}\right)\left(f\right)\right\|_{B\left(\ell^{p}\left(K_{u}\right)\right)}.
$$
The \emph{reduced $L^{p}$-operator algebra} $F^{p}_{red}\left(K\right)$ is the completion of $\mathcal{C}\left(K\right)$ in this norm. Similarly, for every $n\in\mathbb{N}$ and every $f\in M_{n}\left(\mathcal{C}\left(K\right)\right)$ the matrix norm is
$$
    \left\|f\right\|_{M_{n}\left(F^{p}_{red}\left(K\right)\right)}=\sup_{u\in K^{\left(0\right)}}\left\|\left(\operatorname{Ind}\delta_{u}\right)_{n}\left(f\right)\right\|_{B\left(\ell_{n}^{p}\left(K_{u}\right)\right)}.
$$
These matrix norms are those inherited from the direct sum of the regular representations on $\bigoplus_{u\in K^{\left(0\right)}}^{p}\ell^p\left(K_u\right)$.

Recall that the \emph{$I$-norm} of $f\in \mathcal{C}\left(K\right)$ is defined by
$$
    \left\|f\right\|_{I}=\max\left\{\sup_{u\in K^{\left(0\right)}}\sum_{\gamma\in K_{u}}\left|f\left(\gamma\right)\right|,\sup_{u\in K^{\left(0\right)}}\sum_{\gamma\in K^{u}}\left|f\left(\gamma\right)\right|\right\}.
$$
We also use the maximal bisection norm
\[
    \left\|f\right\|_{\max}^{\mathrm{Bis}\left(K\right)}
    =
    \inf\left\{
    \sum_{i=1}^{m}\left\|f_i\right\|_\infty:
    f=\sum_{i=1}^{m}f_i,\quad
    f_i\in C_c\left(V_i\right),\
    V_i\in\mathrm{Bis}\left(K\right)
    \right\}.
\]
This is a submultiplicative norm and $\left\|f\right\|_I\leq\left\|f\right\|_{\max}^{\mathrm{Bis}\left(K\right)}$~\cite[Lemma~4.5 and Remark~4.7]{bisection}.

Let $\mathcal R_K$ denote the family of all $I$-contractive representations of $\mathcal C\left(K\right)$ on $L^p$ spaces.
By~\cite[Theorem~5.13(4)]{bisection}, these are precisely the representations on $L^p$ spaces that are contractive for the maximal bisection norm.

The \emph{full $L^p$-operator algebra} $F^p\left(K\right)$ is the completion of $\mathcal C\left(K\right)$ in the norm
\[
    \left\|f\right\|_{L^p}
    =
    \sup_{\pi\in\mathcal R_K}\left\|\pi\left(f\right)\right\|.
\]
Its matrix norms are given by
\[
    \left\|f\right\|_{M_n\left(F^p\left(K\right)\right)}
    =
    \sup_{\pi\in\mathcal R_K}\left\|\pi_n\left(f\right)\right\|,
    \qquad f\in M_n\left(\mathcal C\left(K\right)\right).
\]

The same matrix norms are obtained if we restrict the supremum to non-degenerate representations whose restrictions to $C_0\left(K^{\left(0\right)}\right)$ act by multiplication operators (see~\cite[Proposition~5.10]{bisection}).

\begin{remark}\label{rem reduced bounded by full}
    Every regular representation $\operatorname{Ind}\delta_{u}$ is $I$-contractive, so comparing the suprema gives $\left\|f\right\|_{M_{n}\left(F^{p}_{red}\left(K\right)\right)}\le\left\|f\right\|_{M_{n}\left(F^{p}\left(K\right)\right)}$ for all $n$ and $f\in M_{n}\left(\mathcal{C}\left(K\right)\right)$; hence the identity of $\mathcal{C}\left(K\right)$ extends to a $p$-completely contractive homomorphism $F^{p}\left(K\right)\longrightarrow F^{p}_{red}\left(K\right)$.
\end{remark}

We first record the extension lemma behind the full-norm part.

\begin{lemma}\label{extension lemma}
    Let $K$ be a locally compact, locally Hausdorff, \'etale groupoid with locally compact Hausdorff unit space and let $U\subseteq K^{\left(0\right)}$ be open. Suppose that $\pi$ is an $I$-contractive non-degenerate representation of $\mathcal{C}\left(K|_{U}\right)$ on an $L^{p}$ space $E$. Then there are a $\left\|\cdot\right\|^{\mathrm{Bis}\left(K\right)}_{\max}$-contractive representation $\hat{\pi}$ of $\mathcal{C}\left(K\right)$ on an $L^{p}$ space $\hat{E}$ and an isometric embedding $J:E\hookrightarrow\hat{E}$ such that
    \[
        \hat{\pi}\left(j_{U}f\right)\,J=J\,\pi\left(f\right)
    \]
    for all $f\in\mathcal{C}\left(K|_{U}\right)$, where $j_{U}:\mathcal{C}\left(K|_{U}\right)\longrightarrow\mathcal{C}\left(K\right)$ is extension by zero.
\end{lemma}

\begin{proof}
    \emph{Case 1: $U$ is full,} that is, $r\left(s^{-1}\left(U\right)\right)=K^{\left(0\right)}$. Then $\pi$ is $\left\|\cdot\right\|^{\mathrm{Bis}\left(K\right)}_{\max}$-contractive by~\cite[Theorem~5.13(4)]{bisection}, and the construction of~\cite[Theorem~5.2, Case~1]{chung2026moritaequivalenceetale}, which uses the isometry only in its last line, carries over verbatim to give $\hat{E}$, $J$ and $\hat{\pi}$ with $\hat{\pi}\left(j_Uf\right)J=J\pi\left(f\right)$.

    \emph{Case 2: $U$ is invariant,} that is, $s^{-1}\left(U\right)=r^{-1}\left(U\right)$. Here we take $\hat{E}=E$, $J=\mathrm{id}_E$ and $\hat{\pi}=\pi\circ\rho$, where $\rho:\mathcal{C}\left(K\right)\longrightarrow\mathcal{C}\left(K|_{U}\right)$ is the restriction map; it is a homomorphism because invariance of $U$ forces $\eta\in K|_{U}$ whenever $r\left(\eta\right)=s\left(\gamma\right)$ with $\gamma\in K|_{U}$. As $\rho\left(j_Uf\right)=f$, the exchange relation reduces to $\hat{\pi}\left(j_Uf\right)=\pi\left(f\right)$, and $\hat{\pi}$ is $\left\|\cdot\right\|^{\mathrm{Bis}\left(K\right)}_{\max}$-contractive since
    \[
        \left\|\hat{\pi}\left(h\right)\right\|=\left\|\pi\left(\rho\left(h\right)\right)\right\|\le\left\|\rho\left(h\right)\right\|_I\le\left\|h\right\|_I\le\left\|h\right\|^{\mathrm{Bis}\left(K\right)}_{\max}
    \]
    for $h\in\mathcal{C}\left(K\right)$.

    \emph{Case 3: general case.} Let $W=r\left(s^{-1}\left(U\right)\right)$ be the saturation of $U$; then $U$ is full in $K|_{W}$ and $W$ is invariant in $K$. By Case 1 applied to $\left(K|_{W},U\right)$, there are an $L^{p}$-space $\hat{E}$, an isometric embedding $J:E\hookrightarrow\hat{E}$ and a representation $\hat{\pi}'$ of $\mathcal{C}\left(K|_{W}\right)$ on $\hat{E}$ with $\hat{\pi}'\left(j^{W}_{U}f\right)J=J\pi\left(f\right)$ for $f\in\mathcal{C}\left(K|_{U}\right)$, where $j^{W}_{U}$ is extension by zero. Composing with the restriction $\rho_{W}:\mathcal{C}\left(K\right)\longrightarrow\mathcal{C}\left(K|_{W}\right)$ from Case 2 gives $\hat{\pi}=\hat{\pi}'\circ\rho_{W}$, with
    \[
        \hat{\pi}\left(j_Uf\right)J=\hat{\pi}'\left(j^{W}_{U}f\right)J=J\pi\left(f\right)
        \qquad\left(f\in\mathcal{C}\left(K|_{U}\right)\right),
    \]
    and $\left\|\hat{\pi}\left(h\right)\right\|\le\left\|\rho_{W}\left(h\right)\right\|^{\mathrm{Bis}\left(K|_{W}\right)}_{\max}\le\left\|h\right\|^{\mathrm{Bis}\left(K\right)}_{\max}$. In all three cases $\hat{\pi}$ is $I$-contractive by~\cite[Theorem~5.13(4)]{bisection}.
\end{proof}

The following theorem strengthens the isometric embedding results in~\cite[Theorems~3.2 and~5.2] {chung2026moritaequivalenceetale} to $p$-complete isometries.

\begin{theorem}\label{thm open reduction}
    Let $K$ be a locally compact, locally Hausdorff, \'etale groupoid with locally compact Hausdorff unit space, and let $U\subseteq K^{\left(0\right)}$ be open. Then extension by zero induces $p$-completely isometric homomorphisms
    $$
        j_{U}:F^{p}_{red}\left(K|_{U}\right)\longrightarrow F^{p}_{red}\left(K\right),
        \qquad
        j_{U}:F^{p}\left(K|_{U}\right)\longrightarrow F^{p}\left(K\right).
    $$
\end{theorem}

\begin{proof}
    \textup{(1)} For the reduced case. Fix $n\in\mathbb{N}$, $f\in M_{n}\left(\mathcal{C}\left(K|_{U}\right)\right)$ and $w\in K^{\left(0\right)}$, and put $g=j_{U}\left(f\right)$ and $K^{U}_{w}=\{\gamma\in K_{w}:r\left(\gamma\right)\in U\}$. With respect to the decomposition
    \[
        \ell^{p}_{n}\left(K_{w}\right)=\ell^{p}_{n}\left(K^{U}_{w}\right)\oplus_{p}\ell^{p}_{n}\left(K_{w}\setminus K^{U}_{w}\right),
    \]
    the operator $\left(\operatorname{Ind}^{K}\delta_{w}\right)_{n}\left(g\right)$ acts as zero on the second summand and preserves the first. If $K^{U}_{w}$ is nonempty, choose $\eta\in K^{U}_{w}$ and put $u=r\left(\eta\right)\in U$. Right multiplication by $\eta$ gives a bijection
    \[
        \left(K|_{U}\right)_{u}\longrightarrow K^{U}_{w},\qquad \gamma\longmapsto\gamma\eta,
    \]
    and the induced invertible isometry $U:\ell^{p}\left(\left(K|_{U}\right)_{u}\right)\longrightarrow\ell^{p}\left(K^{U}_{w}\right)$ satisfies
    \[
        \left(\operatorname{Ind}^{K}\delta_{w}\right)_{n}\left(g\right)\,U_{n}=U_{n}\left(\operatorname{Ind}^{K|_{U}}\delta_{u}\right)_{n}\left(f\right)
    \]
    on $\ell^{p}_{n}\left(K^{U}_{w}\right)$. As $U_{n}$ is an isometry and $\left(\operatorname{Ind}^{K}\delta_{w}\right)_{n}\left(g\right)$ vanishes on the second summand, this gives
    \[
        \left\|\left(\operatorname{Ind}^{K}\delta_{w}\right)_{n}\left(g\right)\right\|\leq\left\|\left(\operatorname{Ind}^{K|_{U}}\delta_{u}\right)_{n}\left(f\right)\right\|\leq\left\|f\right\|_{M_{n}\left(F^{p}_{red}\left(K|_{U}\right)\right)},
    \]
    and the same inequality clearly holds when $K^{U}_{w}$ is empty. Taking the supremum over $w\in K^{\left(0\right)}$ gives $\left\|g\right\|_{M_{n}\left(F^{p}_{red}\left(K\right)\right)}\leq\left\|f\right\|_{M_{n}\left(F^{p}_{red}\left(K|_{U}\right)\right)}$.

    For $u\in U$ we have $K^{U}_{u}=\left(K|_{U}\right)_{u}$, and the restriction of $\left(\operatorname{Ind}^{K}\delta_{u}\right)_{n}\left(g\right)$ to $\ell^{p}_{n}\left(K^{U}_{u}\right)$ equals $\left(\operatorname{Ind}^{K|_{U}}\delta_{u}\right)_{n}\left(f\right)$; taking the supremum over $u\in U$ gives the reverse inequality, so $j_{U}$ is $p$-completely isometric for the reduced norms.

    \textup{(2)} For the full case. Extension by zero preserves the $I$-norm, so $j_{U}$ is $p$-completely contractive: for every $I$-contractive representation $\rho$ of $\mathcal{C}\left(K\right)$, the composition $\rho\circ j_{U}$ is $I$-contractive, whence
    \[
        \left\|j_{U}f\right\|_{M_{n}\left(F^{p}\left(K\right)\right)}\leq\left\|f\right\|_{M_{n}\left(F^{p}\left(K|_{U}\right)\right)}
        \qquad\left(f\in M_{n}\left(\mathcal{C}\left(K|_{U}\right)\right)\right).
    \]

    For the reverse inequality, let $\pi$ be an $I$-contractive non-degenerate representation of $\mathcal{C}\left(K|_{U}\right)$ on an $L^{p}$-space $E$. By Lemma~\ref{extension lemma}, there are an $I$-contractive representation $\hat{\pi}$ of $\mathcal{C}\left(K\right)$ on an $L^{p}$-space $\hat{E}$ and an isometric embedding $J:E\longrightarrow\hat{E}$ such that $\hat{\pi}\left(j_{U}f\right)\,J=J\,\pi\left(f\right)$ for all $f\in\mathcal{C}\left(K|_{U}\right)$. Fixing $n$ and $f=\left(f_{ij}\right)\in M_{n}\left(\mathcal{C}\left(K|_{U}\right)\right)$, the exchange relation holds entrywise, so $\left(\hat{\pi}\circ j_{U}\right)_{n}\left(f\right)J_{n}=J_{n}\pi_{n}\left(f\right)$, and the isometry of $J_{n}=\operatorname{diag}\left(J,\dots,J\right)$ gives $\left\|\pi_{n}\left(f\right)\right\|\leq\left\|\hat{\pi}_{n}\left(j_{U}f\right)\right\|$. Taking the supremum over all $I$-contractive representations $\pi$ of $\mathcal{C}\left(K|_{U}\right)$ yields $\left\|f\right\|_{M_{n}\left(F^{p}\left(K|_{U}\right)\right)}\leq\left\|j_{U}f\right\|_{M_{n}\left(F^{p}\left(K\right)\right)}$, which together with the contractivity established above gives equality at every matrix level.
\end{proof}

\begin{corollary}\label{cor corner embedding}
    Let $G$ and $H$ be locally compact, locally Hausdorff, \'etale groupoids with Hausdorff unit spaces, let $Z$ be a $\left(G,H\right)$-equivalence, and let $L$ be the associated linking groupoid. The canonical diagonal corner embeddings
    \[
        F^p\left(G\right)\longrightarrow F^p\left(L\right),
        \qquad
        F^p\left(H\right)\longrightarrow F^p\left(L\right)
    \]
    and
    \[
        F^p_{red}\left(G\right)\longrightarrow F^p_{red}\left(L\right),
        \qquad
        F^p_{red}\left(H\right)\longrightarrow F^p_{red}\left(L\right)
    \]
    are $p$-completely isometric homomorphisms.
\end{corollary}

\begin{proof}
    The subsets $G^{\left(0\right)}$ and $H^{\left(0\right)}$ are open in $L^{\left(0\right)}$, and $L|_{G^{\left(0\right)}}=G$, $L|_{H^{\left(0\right)}}=H$. The assertion follows from Theorem~\ref{thm open reduction}.
\end{proof}

We next record the two pairings that will be needed below. They are given by
$$
    \left\langle\varphi,\psi\right\rangle_{G}\left(\gamma\right)=\sum_{w\in r_{Z}^{-1}\left(r\left(\gamma\right)\right)}\varphi\left(w\right)\,\psi\left(\overline{\gamma^{-1}w}\right),
    \qquad \gamma\in G,
$$
$$
    \left\langle\psi,\varphi\right\rangle_{H}\left(\eta\right)=\sum_{z\in s_{Z}^{-1}\left(r\left(\eta\right)\right)}\psi\left(\bar z\right)\,\varphi\left(z\eta\right),
    \qquad \eta\in H,
$$
for $\varphi\in \mathcal{C}\left(Z\right)$ and $\psi\in \mathcal{C}\left(Z^{op}\right)$.

For the linking groupoid, we need the $p$-operator space structures of the corners $\mathcal{C}\left(Z\right)$ and $\mathcal{C}\left(Z^{op}\right)$ of $F^{p}\left(L\right)$ and of $F^{p}_{red}\left(L\right)$. We identify $M_{m,n}\left(\mathcal{C}\left(Z\right)\right)$ with the image of the following embedding
$$
    M_{m,n}\left(\mathcal{C}\left(Z\right)\right)\longrightarrow M_{m,n}\left(\mathcal{C}\left(L\right)\right),\qquad
    \left(x_{ij}\right)\longmapsto\left(\begin{pmatrix}0&x_{ij}\\0&0\end{pmatrix}\right)_{ij}.
$$
Let $X$ denote the completion of $\mathcal{C}\left(Z\right)$ in the norm $\left\|\cdot\right\|_{F^{p}\left(L\right)}$, and let $X_{red}$ denote the completion of $\mathcal{C}\left(Z\right)$ in the norm $\left\|\cdot\right\|_{F^{p}_{red}\left(L\right)}$. The same construction with $Z^{op}$ in place of $Z$ gives $Y$ and $Y_{red}$.

The following lemma provides contractive approximate identities with the required row and column factorizations.

\begin{lemma}\label{lem cai finite sums}
    Both $F^p\left(G\right)$ and $F^p_{red}\left(G\right)$ have a common two-sided contractive approximate identity $\left(e_K^G\right)_K$ consisting of nonnegative functions in $C_c\left(G^{\left(0\right)}\right)$. Each $e_K^G$ admits a factorization
    \[
        e_K^G=\sum_{i=1}^{n_K}
        \langle\varphi_i,\psi_i\rangle_G,
    \]
    where $\varphi_i\in C_c\left(V_i\right)$, $\psi_i\in C_c\left(\bar V_i\right)$ for open bisections $V_i\subseteq Z$, and
    \[
        \left\|\left(\varphi_1,\cdots,\varphi_{n_K}\right)\right\|_{M_{1,n_K}\left(X\right)}
        \leq1,\qquad
        \left\|\left(\psi_1,\cdots,\psi_{n_K}\right)^t\right\|_{M_{n_K,1}\left(Y\right)}
        \leq1.
    \]
    The same norm estimates hold in the reduced completions.
    The corresponding assertions hold for $H$, with $Z$ replaced by $Z^{op}$.
\end{lemma}

\begin{proof}
    We prove the assertions for $G$.
    For each compact subset $K$ of $G^{\left(0\right)}$, choose $e_K^G\in C_c\left(G^{\left(0\right)}\right)$ with $0\leq e_K^G\leq1$ and $e_K^G=1$ on $K$.
    Directing the compact subsets by inclusion gives a common contractive approximate identity for both algebras: indeed, $\left\|e_K^G\right\|_I\leq1$, and a finite bisection decomposition shows that $e_K^G*f=f=f*e_K^G$ eventually for
    every $f\in\mathcal C\left(G\right)$.

    Fix $K$ and put $K'=\operatorname{supp}\left(e_K^G\right)$.
    If $e_K^G=0$, the factorization is trivial. Otherwise, by surjectivity of $r_Z$ and compactness of $K'$, choose finitely many open bisections $V_i\subseteq Z$ and nonnegative functions $\sigma_i\in C_c\left(U_i\right)$, where $U_i=r_Z\left(V_i\right)$, such that $s=\sum_i\sigma_i$ is strictly positive on $K'$. Set
    \[
        a_i=e_K^G\sigma_i/s
    \]
    on $\{s>0\}$ and extend by zero elsewhere. Then $a_i\in C_c\left(U_i\right)$ are nonnegative and $\sum_i a_i=e_K^G$.

    Put $h_i=a_i^{1/q}$ and $g_i=a_i^{1/p}$, and define
    \[
        \varphi_i\left(z\right)=h_i\left(r_Z\left(z\right)\right),\qquad
        \psi_i\left(\bar z\right)=g_i\left(r_Z\left(z\right)\right)
        \qquad\left(z\in V_i\right).
    \]
    These belong to $C_c\left(V_i\right)$ and $C_c\left(\bar V_i\right)$, respectively.
    Since $V_i\bar V_i=U_i$, convolution gives $\langle\varphi_i,\psi_i\rangle_G =h_ig_i=a_i$, and hence the asserted factorization.

    Choose $\theta_i\in C_c\left(V_i\right)$ with $0\leq\theta_i\leq1$ and $\theta_i=1$ on $\left(r_Z|_{V_i}\right)^{-1}\left(\operatorname{supp}a_i\right)$. Writing $\bar\theta_i\left(\bar z\right)=\theta_i\left(z\right)$, we have
    \[
        \varphi_i=h_i*\theta_i,\qquad
        \psi_i=\bar\theta_i*g_i.
    \]
    To estimate the full rectangular norms, it suffices to consider the non-degenerate $I$-contractive representations $\pi$ of $\mathcal C\left(L\right)$ on $L^p$ spaces whose restrictions to $C_0\left(L^{\left(0\right)}\right)$ act by multiplication operators.
    Write $E$ for the underlying $L^p$ space and $\pi\left(f\right)=M_{\pi_0\left(f\right)}$ on $C_0\left(L^{\left(0\right)}\right)$, where $\pi_0$ is a contractive $\ast$-homomorphism into $L^\infty$.

    The operators $\pi\left(\theta_i\right)$ and $\pi\left(\bar\theta_i\right)$ are contractive, since the functions are supported in
    bisections and have $I$-norm at most one. Moreover,
    \[
        \sum_i|\pi_0\left(h_i\right)|^q
        =\sum_i|\pi_0\left(g_i\right)|^p
        =\pi_0\left(e_K^G\right)\leq1
    \]
    almost everywhere. For $\xi=\left(\xi_1,\cdots,\xi_{n_K}\right)^t\in\ell^p_{n_K}\left(E\right)$, H\"older's inequality gives, at almost every point $x$ of the underlying measure space,
    \[
        \begin{aligned}
            \left|\sum_i\pi_0\left(h_i\right)\left(x\right)\xi_i\left(x\right)\right|
            &\le\left(\sum_i|\pi_0\left(h_i\right)\left(x\right)|^q\right)^{1/q}
            \left(\sum_i|\xi_i\left(x\right)|^p\right)^{1/p}\\
            &\le\left(\sum_i|\xi_i\left(x\right)|^p\right)^{1/p},
        \end{aligned}
    \]
    and integrating over $x$ yields
    \[
        \left\|\sum_i\pi\left(h_i\right)\xi_i\right\|^p
        \le\int\sum_i|\xi_i\left(x\right)|^p\,d\mu\left(x\right)
        =\sum_i\left\|\xi_i\right\|^p.
    \]
    Thus the row
    \[
        \left(\pi\left(h_1\right),\cdots,\pi\left(h_{n_K}\right)\right)
    \]
    is contractive, and the column
    \[
        \left(\pi\left(g_1\right),\cdots,\pi\left(g_{n_K}\right)\right)^t
    \]
    is treated in the same way, with $g_i$ in place of $h_i$. The factorizations
    \[
        \begin{aligned}
            \left(\pi\left(\varphi_1\right),\cdots,\pi\left(\varphi_{n_K}\right)\right)
            &=\left(\pi\left(h_1\right),\cdots,\pi\left(h_{n_K}\right)\right)
            \operatorname{diag}\left(\pi\left(\theta_1\right),\cdots,\pi\left(\theta_{n_K}\right)\right),\\
            \left(\pi\left(\psi_1\right),\cdots,\pi\left(\psi_{n_K}\right)\right)^t
            &=\operatorname{diag}\left(\pi\left(\bar\theta_1\right),\cdots,\pi\left(\bar\theta_{n_K}\right)\right)
            \left(\pi\left(g_1\right),\cdots,\pi\left(g_{n_K}\right)\right)^t
        \end{aligned}
    \]
    therefore give the required rectangular norm bounds upon taking the supremum over $\pi$.
    The reduced estimates follow from Remark~\ref{rem reduced bounded by full}. The proof for $H$ is identical.
\end{proof}

The following theorem strengthens the Banach Morita equivalence results of~\cite[Theorem~4.4 and Corollary~5.3]
{chung2026moritaequivalenceetale} to $p$-strong Morita equivalences.

\begin{theorem}\label{thm groupoid morita full}
    \label{thm groupoid morita}
    Let $G$ and $H$ be equivalent locally compact, locally Hausdorff, \'etale groupoids with Hausdorff unit spaces.
    Then $F^p\left(G\right)$ and $F^p\left(H\right)$ are $p$-strongly Morita equivalent, and so are $F^p_{red}\left(G\right)$ and $F^p_{red}\left(H\right)$.
\end{theorem}

\begin{proof}
    We first consider the full algebras.
    By Corollary~\ref{cor corner embedding}, we may identify $F^p\left(G\right)$ and $F^p\left(H\right)$ with their respective diagonal subalgebras of $F^p\left(L\right)$.

    The off-diagonal spaces $X$ and $Y$ are $F^p\left(G\right)$-$F^p\left(H\right)$ and $F^p\left(H\right)$-$F^p\left(G\right)$ bimodules, respectively, and their pairings are given by multiplication in $F^p\left(L\right)$.
    All the module actions and pairings are $p$-completely contractive, since multiplication in $F^p\left(L\right)$ is $p$-completely contractive.
    The balancing, bimodule and compatibility identities follow from associativity.

    The diagonal contractive approximate identities of Lemma~\ref{lem cai finite sums} act on the corresponding sides of $X$ and $Y$ as approximate identities. Indeed, on each of $\mathcal C\left(Z\right)$ and $\mathcal C\left(Z^{op}\right)$, this follows by taking a finite bisection decomposition and using the compactness of the source and range images of the supports of its summands.
    It then follows on $X$ and $Y$ by density and contractivity. Thus the four module actions are non-degenerate.

    By Lemma~\ref{lem cai finite sums}, both diagonal algebras have contractive approximate identities whose elements
    are finite sums of pairings with contractive row and column factors.
    Theorem~\ref{lemma2.9} therefore shows that both pairing linearizations on the $p$-Haagerup tensor products are complete quotient maps.
    Hence these bimodules and pairings constitute a $p$-Morita context.

    For the reduced algebras, the same argument applies to the off-diagonal spaces $X_{red}$ and $Y_{red}$ in
    $F^p_{red}\left(L\right)$, using Corollary~\ref{cor corner embedding} and the reduced estimates of Lemma~\ref{lem cai finite sums}.
\end{proof}

\subsection{\texorpdfstring{$\ell^p$ uniform Roe and uniform algebras}{lp uniform Roe and uniform algebras}}\label{sec coarse}
In this subsection $Z$ is a metric space with \emph{bounded geometry}, that is, there is $N_{R}\in\mathbb{N}$ such that every ball of radius $R$ in $Z$ contains at most $N_{R}$ points for every $R\geq0$. We write $e_{w}$ for the standard basis vector of $\ell^{p}\left(Z\right)$ at $w$, and for $T=\left(T_{zw}\right)_{z,w\in Z}\in B\left(\ell^{p}\left(Z\right)\right)$ with $T_{zw}=\left(Te_{w}\right)\left(z\right)$ we call $\operatorname{prop}\left(T\right)=\sup\{d\left(z,w\right):z,w\in Z,\ T_{zw}\neq0\}$ the \emph{propagation} of $T$.
\begin{definition}\label{def uniform roe}
    Let $\mathbb{C}^{p}_{u}[Z]$ be the unital algebra of all bounded operators on $\ell^{p}\left(Z\right)$ of finite propagation. The \emph{$\ell^{p}$ uniform Roe algebra} $B^{p}_{u}\left(Z\right)$ is the norm closure of $\mathbb{C}^{p}_{u}[Z]$ in $B\left(\ell^{p}\left(Z\right)\right)$.
\end{definition}

For operators on $\ell^p\left(Z,\ell^p\right)$, propagation is defined in the same way using the operator-valued matrix entries $T_{zw}\in B\left(\ell^p\right)$.

\begin{definition}\label{def uniform algebra}
    Let $U\mathbb{C}^{p}[Z]$ be the algebra of all bounded operators $T$ on $\ell^{p}\left(Z,\ell^{p}\right)$ of finite propagation for which there is $N\in\mathbb{N}$ with $\operatorname{rank}\left(T_{zw}\right)\leq N$ for all $z,w\in Z$. The \emph{$\ell^{p}$ uniform algebra} $UB^{p}\left(Z\right)$ is the norm closure of $U\mathbb{C}^{p}[Z]$ in $B\left(\ell^{p}\left(Z,\ell^{p}\right)\right)$.
\end{definition}

Put $A=UB^p\left(Z\right)$ and $B=B_u^p\left(Z\right)$.
Both are $L^p$-operator algebras with their inherited matrix norms.
We recall the equivalence bimodules from~\cite[Theorem~3.1]{Chung}.

Let $X_{\mathrm{alg}}$ consist of the finite propagation matrices $\left(\xi_{zw}\right)_{z,w\in Z}$ with entries in $\ell^p$ such that $\sup_{z,w}\left\|\xi_{zw}\right\|<\infty$. Such matrices act by
\[
    \left(\xi\eta\right)_z=\sum_{w\in Z}\xi_{zw}\eta_w
    \qquad\left(\eta\in\ell^p\left(Z\right)\right).
\]
Let $Y_{\mathrm{alg}}$ consist of the finite propagation matrices $\left(\zeta_{zw}\right)_{z,w\in Z}$ with entries in $\ell^q$ such that $\sup_{z,w}\left\|\zeta_{zw}\right\|<\infty$, acting by
\[
    \left(\zeta\eta\right)_z
    =\sum_{w\in Z}\langle\zeta_{zw},\eta_w\rangle
    \qquad\left(\eta\in\ell^p\left(Z,\ell^p\right)\right).
\]
Bounded geometry ensures that these operators are bounded.
Let $X$ and $Y$ be the norm closures of $X_{\mathrm{alg}}$ and $Y_{\mathrm{alg}}$ in their respective operator spaces, with the inherited $p$-operator space structures.

Composition of operators gives bounded $A$-$B$ and $B$-$A$ bimodule structures on $X$ and $Y$, respectively, together with pairings
\[
    \left(x,y\right)=xy\in A,\qquad
    [y,x]=yx\in B.
\]
Indeed, these products preserve finite propagation on the algebraic subspaces.
For $x\in X_{\mathrm{alg}}$ and $y\in Y_{\mathrm{alg}}$, the blocks of $xy$ are sums of a uniformly bounded number of rank-one operators, so $xy\in U\mathbb{C}^p[Z]$. The remaining module and pairing inclusions follow by matrix multiplication and passage to norm closures. All the actions and pairings are $p$-completely contractive, and the balancing and compatibility identities follow from associativity of operator composition.

We first establish the complete quotient property of the $B$-valued pairing.

\begin{proposition}\label{prop coarse quotient B}
    The module actions on $X$ and $Y$ are non-degenerate, and the map
    \[
        Y\overset{h_p}{\otimes}_{A}X
        \longrightarrow B
    \]
    induced by $[\cdot,\cdot]$ is a complete quotient map.
\end{proposition}

\begin{proof}
    Let $u$ be the first standard basis vector of $\ell^p$ and let $v$ be the first coordinate functional in $\ell^q$.
    Define diagonal operators $x_0\in X$ and $y_0\in Y$ by
    \[
        \left(x_0\eta\right)_z=\eta_z u,\qquad
        \left(y_0\xi\right)_z=\langle v,\xi_z\rangle.
    \]
    Then $\left\|x_0\right\|,\left\|y_0\right\|\leq1$ and $y_0x_0=1_B$.

    The right $B$-action on $X$ and the left $B$-action on $Y$ are non-degenerate because $B$ is unital and these actions are unital. The other two actions are non-degenerate since $x=\left(xy_0\right)x_0$ and $y=y_0\left(x_0y\right)$ with $xy_0,x_0y\in A$, so $AX=X$ and $YA=Y$.

    The constant approximate identity $1_B=[y_0,x_0]$ has a factorization with contractive factors, so Theorem~\ref{lemma2.9} gives the complete quotient property.
\end{proof}

It remains to verify that the map
\[
    X\overset{h_{p}}{\otimes}_{B^{p}_{u}\left(Z\right)}Y
    \longrightarrow UB^{p}\left(Z\right)
\]
induced by $\left(\cdot,\cdot\right)$ is a complete quotient map. Theorem~\ref{lemma2.9} reduces this to constructing a two-sided contractive approximate identity whose elements are finite sums of pairings with contractive row and column factors.

\begin{lemma}\label{lem coarse subspaces}
    Let $d\in\mathbb N$ and $\varepsilon>0$.
    There exists $k=k\left(p,d,\varepsilon\right)\in\mathbb N$ such that, whenever $E\subseteq\ell^p$ and $F\subseteq\ell^q$ are subspaces of dimension at most $d$, there are contractions
    \[
        U:\ell_k^p\longrightarrow\ell^p,\qquad
        V:\ell^p\longrightarrow\ell_k^p
    \]
    such that $P=UV$ is a projection satisfying
    \[
        \left\|\left(I-P\right)|_E\right\|\leq\varepsilon,\qquad
        \left\|\left(I-P^*\right)|_F\right\|\leq\varepsilon.
    \]
\end{lemma}

\begin{proof}
    Choose normalized Auerbach bases $\xi_1,\cdots,\xi_r$ of $E$ and $\eta_1,\cdots,\eta_s$ of $F$, where $r,s\leq d$. Thus the coefficients of a vector in either basis have absolute value at most the norm of that vector.

    Define a nonnegative sequence $h$ by
    \[
        h\left(t\right)^p
        =\sum_{i=1}^r|\xi_i\left(t\right)|^p
        +\sum_{j=1}^s|\eta_j\left(t\right)|^q.
    \]
    Then
    \[
        \sum_t h\left(t\right)^p=r+s\leq2d.
    \]
    If $h=0$, the zero maps satisfy the conclusion for any $k$. Otherwise, put $S=\{t:h\left(t\right)>0\}$ and define on $S$
    \[
        f_i\left(t\right)=\frac{\xi_i\left(t\right)}{h\left(t\right)},\qquad
        g_j\left(t\right)=\frac{\eta_j\left(t\right)}{h\left(t\right)^{p-1}}.
    \]
    All these functions have absolute value at most one.

    Fix $\delta>0$ sufficiently small that
    \[
        2d\delta
        \max\{\left(2d\right)^{1/p},\left(2d\right)^{1/q}\}
        \leq\varepsilon.
    \]
    Partition the closed unit disc into finitely many sets of diameter at most $\delta$.
    The corresponding product partition, applied to the tuples
    \[
        \left(f_1\left(t\right),\cdots,f_r\left(t\right),
        g_1\left(t\right),\cdots,g_s\left(t\right)\right),\qquad t\in S,
    \]
    gives a partition $\mathcal P$ of $S$ into nonempty sets on each of which every $f_i$ and every $g_j$ has oscillation at most $\delta$. The number $m=|\mathcal P|$ of sets in $\mathcal P$ is bounded in terms of $d$ and $\delta$ only; take a uniform upper bound $k\geq m$, and write $\mathcal P=\{C_1,\cdots,C_m\}$.

    For each $1\leq l\leq m$, put $c_l=\sum_{t\in C_l}h\left(t\right)^p$, $u_l=c_l^{-1/p}h\mathbf1_{C_l}$ and $v_l=c_l^{-1/q}h^{p-1}\mathbf1_{C_l}$.
    Then $\left\|u_l\right\|_p=\left\|v_l\right\|_q=1$, and the disjointness of the supports gives $\langle v_l,u_{l'}\rangle=\delta_{l,l'}$. Define
    \[
        \begin{aligned}
            U&:\ell_k^p\longrightarrow\ell^p,\quad U\left(a\right)=\sum_{l=1}^m a_l u_l,\\
            V&:\ell^p\longrightarrow\ell_k^p,\quad V\left(x\right)=\left(\langle v_1,x\rangle,\cdots,\langle v_m,x\rangle,0,\cdots,0\right).
        \end{aligned}
    \]
    The restriction of $U$ to the first $m$ coordinates is isometric, $V$ is contractive by H\"older's inequality, and since $VU$ is the coordinate projection onto the first $m$ coordinates, the operator $P=UV$ is a contractive projection.

    Choose $t_l\in C_l$ for each $1\leq l\leq m$. The vectors
    \[
        \widetilde\xi_i=\sum_{l=1}^m f_i\left(t_l\right)h\mathbf1_{C_l}
        \quad\text{and}\quad
        \widetilde\eta_j=\sum_{l=1}^m g_j\left(t_l\right)h^{p-1}\mathbf1_{C_l}
    \]
    satisfy $\widetilde\xi_i=P\widetilde\xi_i$ and $\widetilde\eta_j=P^*\widetilde\eta_j$. By the oscillation estimates, $\left\|\xi_i-\widetilde\xi_i\right\|_p\leq\delta\left(2d\right)^{1/p}$ and $\left\|\eta_j-\widetilde\eta_j\right\|_q\leq\delta\left(2d\right)^{1/q}$; consequently $\left\|\left(I-P\right)\xi_i\right\|\leq2\delta\left(2d\right)^{1/p}$ and $\left\|\left(I-P^*\right)\eta_j\right\|\leq2\delta\left(2d\right)^{1/q}$. The coefficient bounds for the Auerbach bases and the choice of $\delta$ give $\left\|\left(I-P\right)|_E\right\|\leq\varepsilon$ and $\left\|\left(I-P^*\right)|_F\right\|\leq\varepsilon$.
\end{proof}

\begin{theorem}\label{thm coarse cai}
    The algebra $UB^p\left(Z\right)$ has a two-sided contractive approximate identity consisting of projections $e_\alpha$ of the form
    \[
        e_\alpha=\sum_{i=1}^{k_\alpha}X_i^\alpha Y_i^\alpha,
    \]
    where $X_i^\alpha\in X$, $Y_i^\alpha\in Y$ and
    \[
        \left\|\left(X_1^\alpha,\cdots,X_{k_\alpha}^\alpha\right)\right\|_{M_{1,k_\alpha}\left(X\right)}
        \leq1,\qquad
        \left\|\left(Y_1^\alpha,\cdots,Y_{k_\alpha}^\alpha\right)^t\right\|_{M_{k_\alpha,1}\left(Y\right)}
        \leq1.
    \]
    Consequently, the map $X\overset{h_p}{\otimes}_{B}Y\longrightarrow A$ induced by $\left(x,y\right)\mapsto xy$ is a complete
    quotient map. 
\end{theorem}

\begin{proof}
    Fix a nonempty finite set $\Omega\subset U\mathbb C^p[Z]$ and $\varepsilon\in\left(0,1\right)$, and choose $R\geq0$ and $N\in\mathbb N$ such that every $T\in\Omega$ has propagation at most $R$ and $\operatorname{rank}\left(T_{zw}\right) \leq N$ for all $z,w\in Z$. For each $z\in Z$, put
    \[
        E_z=\sum_{\substack{T\in\Omega\\
        w\in B\left(z,R\right)}}
        \operatorname{ran}\left(T_{zw}\right),
        \qquad
        F_z=\sum_{\substack{T\in\Omega\\
        w\in B\left(z,R\right)}}
        \operatorname{ran}\left(T_{wz}^*\right).
    \]
    Both spaces have dimension at most $d=|\Omega|N_RN$.
    By Lemma~\ref{lem coarse subspaces}, there are contractions $U_z:\ell_k^p\to\ell^p$ and $V_z:\ell^p\to\ell_k^p$, with a common $k=k\left(p,d,\varepsilon/N_R\right)$, such that $P_z=U_zV_z$ is a projection and
    \[
        \left\|\left(I-P_z\right)|_{E_z}\right\|,\quad
        \left\|\left(I-P_z^*\right)|_{F_z}\right\|
        \leq\varepsilon/N_R.
    \]
    Set $e=\bigoplus_z P_z$, a contractive projection in $U\mathbb C^p[Z]$ since its propagation is zero and its diagonal ranks are at most $k$.
    For $T\in\Omega$ we have $\left\|\left(I-P_z\right)T_{zw}\right\|\le\left(\varepsilon/N_R\right)\left\|T_{zw}\right\|$, and $\left\|T_{zw}\left(I-P_w\right)\right\|\le\left(\varepsilon/N_R\right)\left\|T_{zw}\right\|$ by taking adjoints. By H\"older's inequality, an operator matrix $S$ of propagation at most $R$ satisfies $\left\|S\right\|\leq N_R\sup_{z,w}\left\|S_{zw}\right\|$, since each row and column contains at most $N_R$ nonzero entries. Applying this to $\left(I-e\right)T$ and $T\left(I-e\right)$ yields $\left\|eT-T\right\|,\left\|Te-T\right\|\leq\varepsilon\left\|T\right\|$ for $T\in\Omega$.

    For $1\leq i\leq k$, define diagonal operators
    \[
        \left(X_i\eta\right)_z=\eta_{z}\left(U_{z}e_{i}\right),\qquad
        \left(Y_i\xi\right)_z=\langle e_{i}'\,,V_{z}\xi_z\rangle,
    \]
    where $\left(e_i\right)$ and $\left(e_i'\right)$ are the standard and dual bases of $\ell_k^p$.
    The vectors and functionals have norm at most one, so $X_i\in X_{\mathrm{alg}}$ and $Y_i\in Y_{\mathrm{alg}}$, with $\sum_i X_iY_i=e$.
    For the row $\left(X_1,\cdots,X_k\right)$, we have
    \[
        \begin{aligned}
            \left\|\sum_{i=1}^{k} X_i\xi_i\right\|^p
            &=\sum_{z\in Z} \left\|U_{z}\left(\xi_{1}\left(z\right),\cdots,\xi_{k}\left(z\right)\right)\right\|_{p}^{p}\\
            &\le\sum_{z\in Z}\sum_{i=1}^k|\xi_i\left(z\right)|^p
            =\left\|\left(\xi_{1},\cdots,\xi_{k}\right)^t\right\|^p,
        \end{aligned}
    \]
    so $\left\|\left(X_1,\cdots,X_k\right)\right\|_{M_{1,k}\left(X\right)}\le1$. Similarly,  $\left\|\left(Y_1,\cdots,Y_k\right)^t\right\|_{M_{k,1}\left(Y\right)}\le1$.

    Directing the pairs $\left(\Omega,\varepsilon\right)$ by inclusion and reverse order, respectively, gives the required approximate identity on $U\mathbb C^p[Z]$, hence on $UB^p\left(Z\right)$ by density and uniform contractivity.The complete quotient property follows from Theorem~\ref{lemma2.9}.
\end{proof}

\begin{theorem}\label{thm coarse morita}
    Let $Z$ be a metric space with bounded geometry. Then the $\ell^p$ uniform algebra $UB^p\left(Z\right)$ and the $\ell^p$ uniform Roe algebra $B_u^p\left(Z\right)$ are $p$-strongly Morita equivalent.
\end{theorem}

\begin{proof}
    The bimodule actions and pairings on $X$ and $Y$ are $p$-completely contractive and satisfy the balancing and compatibility identities by associativity of operator composition. Their non-degeneracy follows from Proposition~\ref{prop coarse quotient B}.

    The algebra $B$ has an identity, and $A$ has a contractive approximate identity by Theorem~\ref{thm coarse cai}.
    The complete quotient properties of the two balanced pairing linearizations follow from Proposition~\ref{prop coarse quotient B} and Theorem~\ref{thm coarse cai}.
    By Theorem~\ref{lemma2.9}, the corresponding unbalanced linearizations are also complete quotient maps.

    Thus $\left(A,B,X,Y,\left(\cdot,\cdot\right),[\cdot,\cdot]\right)$ is a $p$-Morita context, as required.
\end{proof}

\section{Funding.}
This work was supported by the Research Start-up Fund of Jilin University (grant number 419080524100).

\section{Declaration of AI use.}
During the development of this work, the authors used ChatGPT to assist with literature search, mathematical exploration, and manuscript preparation. The conclusions and motivation of the paper are due to the authors. The proofs of Theorem~\ref{induced primitive ideal} and Lemma~\ref{lem coarse subspaces} were developed with the assistance of ChatGPT. All AI-generated content was critically reviewed and verified by the authors, who take full responsibility for the mathematical arguments and the content of the manuscript.
\bibliographystyle{plain}
\bibliography{ref}
\end{document}